\documentclass[11pt,reqno,a4paper]{amsart}
\usepackage[top=3.5cm,bottom=4cm,left=3cm,right=3cm,heightrounded,bindingoffset=0mm]{geometry}
\usepackage[utf8]{inputenc}
\usepackage[T1]{fontenc}
\usepackage[english]{babel}
\usepackage{microtype}
\usepackage{lmodern}
\usepackage{amsmath,amsthm,amssymb,mathrsfs}
\usepackage{enumerate} 
\usepackage{graphicx}
\usepackage{svg}
\usepackage{color}
\usepackage{graphicx}
\usepackage{tikz}
\newcommand{\bq}{\begin{equation}}
\newcommand{\eq}{\end{equation}}
\newcommand{\bqa}{\begin{eqnarray*}}
\newcommand{\eqa}{\end{eqnarray*}}

\usepackage{needspace}
\usepackage{aliascnt}
\usepackage{hyperref}
\hypersetup{colorlinks={true},linkcolor={blue},citecolor=blue}
\usepackage[nameinlink,noabbrev,capitalise]{cleveref}
\newcommand{\newaliastheorem}[3]{%
  \newaliascnt{#1}{theo}%
  \newtheorem{#1}[#1]{#2}%
  \aliascntresetthe{#1}%
  \crefname{#1}{#2}{#3}%
  \Crefname{#1}{#2}{#3}%
  \AddToHook{env/#1/begin}{\par\Needspace{4\baselineskip}}%
}
\theoremstyle{plain}
\newtheorem{theo}{Theorem}[section]
\AddToHook{env/theo/begin}{\par\Needspace{4\baselineskip}}
\crefname{theo}{Theorem}{Theorems}
\Crefname{theo}{Theorem}{Theorems}
\newaliastheorem{prop}{Proposition}{Propositions}
\newaliastheorem{lemm}{Lemma}{Lemmas}
\newaliastheorem{coro}{Corollary}{Corollaries}
\newaliastheorem{conj}{Conjecture}{Conjectures}
\newaliastheorem{prob}{Problem}{Problems}
\newaliastheorem{ques}{Question}{Questions}
\newaliastheorem{assu}{Assumption}{Assumptions}
\newaliastheorem{defi}{Definition}{Definitions}
\theoremstyle{remark}
\newaliastheorem{rema}{Remark}{Remarks}
\newaliastheorem{nota}{Notation}{Notations}

\DeclareMathOperator{\curl}{curl}
\DeclareMathOperator{\supp}{supp}
\DeclareMathOperator{\di}{div}

\DeclareSymbolFont{pletters}{OT1}{cmr}{m}{sl}
\DeclareMathSymbol{s}{\mathalpha}{pletters}{`s}

\def\les{\lesssim}

\def\L1{\mathcal{L}^{(1)}}
\def\L2{\mathcal{L}^{(2)}}
\def\L3{\mathcal{L}^{(3)}}

\numberwithin{equation}{section}

\title[Smooth trajectories on bounded domains]{Smoothness and Generic Non-Analyticity of Particle Trajectories for the Two-Dimensional Euler Equations}
\date{\today}

\author{Micka\"el Latocca}
\address{
Laboratoire de Mathématiques et de Modélisation d'\'Evry (LaMME)\\
Université d'\'Evry\\
23 Bd François Mitterrand, 91000 \'Evry-Courcouronnes, France
}
\email[M. Latocca]{mickael.latocca@univ-evry.fr}

\author{Sagbo Marcel Zodji}
\address{
Laboratoire de Mathématiques et de Modélisation d'\'Evry (LaMME)\\
Université d'\'Evry\\
23 Bd François Mitterrand, 91000 \'Evry-Courcouronnes, France
}
\email[S. M. Zodji]{marcel.zodji@univ-evry.fr }

\makeatletter
\def\l@subsection{\@tocline{2}{0pt}{2.5pc}{5pc}{}}
\makeatother
\makeatletter
\def\@tocline#1#2#3#4#5#6#7{\relax
  \ifnum #1>\c@tocdepth 
  \else
    \par \addpenalty\@secpenalty\addvspace{#2}%
    \begingroup \hyphenpenalty\@M
    \@ifempty{#4}{%
      \@tempdima\csname r@tocindent\number#1\endcsname\relax
    }{%
      \@tempdima#4\relax
    }%
    \parindent\z@ \leftskip#3\relax \advance\leftskip\@tempdima\relax
    \rightskip\@pnumwidth plus4em \parfillskip-\@pnumwidth
    #5\leavevmode\hskip-\@tempdima
      \ifcase #1
       \or\or \hskip 1em \or \hskip 2em \else \hskip 3em \fi%
      #6\nobreak\relax
    \dotfill\hbox to\@pnumwidth{\@tocpagenum{#7}}\par
    \nobreak
    \endgroup
  \fi}
\makeatother

\makeatletter
\renewcommand{\@@and}{\&}
\makeatother

\usepackage{hyperref}
\hypersetup{colorlinks={true},linkcolor={blue},citecolor=blue}
\makeatletter
\AddToHook{cmd/appendix/before}{\def\cref@section@alias{appendix}}
\makeatother
\usepackage[nameinlink,noabbrev,capitalise]{cleveref}

\thanks{\textit{Acknowledgements.} M.\,L.\ thanks Luigi De Rosa for the many insightful discussions on this project at all stages of its development. M.\,L. also thanks Vincent Munnier for suggesting that non-uniform analyticity of the trajectories implies generic stronger non analyticity statements by the use of Baire arguments.}

\makeatletter
\renewcommand{\@settitle}{%
  \begin{center}
    \baselineskip16\p@\relax
    \LARGE\bfseries
    \@title
    \par
  \end{center}%
}
\makeatother

\makeatletter
\patchcmd{\@setauthors}
  {\MakeUppercase{\authors}}
  {\large\authors}
  {}
  {\PackageWarning{mydocument}{Failed to patch \string\@setauthors}}
\makeatother

\begin{document}
\newcommand{\nicolas}[1]{{\color{orange} \textbf{Nicolas:} #1}}
\newcommand{\mickael}[1]{{\color{teal} \textbf{Mickaël:} #1}}

\hrule
\vspace{0.5cm}
\maketitle
\hrule 
\vspace{0.4cm}


\begin{abstract}
This article is concerned with time regularity of particle trajectories associated with the weak solutions to the $2d$ incompressible Euler equations. In smooth bounded domains it is proved that solutions $u\in L^{\infty}_tC^{1-}(\overline\Omega)$ give rise to smooth particle trajectories, which improves on the known smoothness of particle trajectories in the Yudovich class. Our proof relies on elliptic structure for the iterated material derivatives \textit{à la Kato}. This result is then complemented with the proof of regularity in time and space for the pressure of the $2d$ Euler equations in any smooth bounded domain. 
The question of analyticity of trajectories in the Yudovich class is then addressed and answered in the negative: on the $2d$ torus, there is a Baire generic set of Yudovich vorticities that lead to non-analytic trajectories. A key observation is the non-uniform analyticity of the trajectories for the Bahouri--Chemin stationary solution, which is leveraged to non-analyticity with a Baire-type argument.
\end{abstract}

\section{Introduction}
Let $\Omega \subset \mathbb{R}^2$ be a smooth simply connected domain. We consider the Euler equations posed on $\Omega$. More precisely the velocity vector field $u=u(t,x)$ and the pressure scalar field $p=p(t,x)$ solve the equations
\begin{equation}
  \label{eq.euler}
  \tag{E}
  \partial_t u + u\cdot \nabla u = -\nabla p, \qquad \operatorname{div} u = 0, \qquad \text{ in } \Omega,
\end{equation}
supplemented with initial condition $u(0)=u^{\rm in}$ and boundary condition $u \cdot \nu = 0$ on $\partial\Omega$ when $\Omega$ has a boundary, and where $\nu$ denotes the unit exterior normal to $\partial\Omega$.

We study the regularity of the trajectories $X_t(x)$ associated with $u$ solving \eqref{eq.euler}: 
\begin{equation}
  \label{eq.trajectories}
  \begin{array}{rcl}
  \frac{\mathrm{d}}{\mathrm{d}t} X_t(x) &=& u(t,X_t(x)) \\ 
  X_0(x) & = & x.
  \end{array}
\end{equation}

\subsection{Main results}

We study the regularity of the solutions to \eqref{eq.trajectories} with vector field $u$ at borderline regularity with uniqueness class such as Yudovich, i.e. with almost $C^1$ regularity in space.
Our main result is the following: 

\begin{theo}[Smoothness of particle trajectories]\label{theo.smoothness}
Let $\Omega \subset \mathbb{R}^2$ be a simply connected smooth bounded domain, and let $u$ be a solution to \eqref{eq.euler} with regularity $L^{\infty}((0,T),C^{\alpha}(\overline{\Omega}))$ for all $\alpha \in (0,1)$. Then for every $x \in \overline{\Omega}$, the trajectories $t \mapsto X_t(x)$ belong to $C^{\infty}([0,T])$. 
\end{theo}

\begin{rema}[Uniformity in the particle intitial position]
An inspection of the proof reveals the uniform estimate for all $k\geq 1$:  
\[
  \sup_{x \in \overline{\Omega}}\left\|\frac{\mathrm{d}^k}{\mathrm{d}t^k} X_\cdot(x)\right\|_{L^{\infty}(0,T)} \leq C(\Omega,k,\alpha)\|u\|^k_{L^{\infty}((0,T),C^{\alpha_k}(\overline{\Omega}))}, \qquad \alpha_k=(k+1)\alpha-k.
\]
\end{rema}

\begin{rema}[Existence and uniqueness in \eqref{eq.trajectories}] 
The existence of solutions to \eqref{eq.trajectories} follows from Peano's theorem. Indeed, we will show that the fluid velocity is Hölder continuous both in space and time.
However, even if $L^{\infty}((0,T),C^{\alpha}(\overline{\Omega}))$ for all $\alpha \in (0,1)$, such a velocity field is in general not log-Lipschitz nor belongs to uniqueness class for \eqref{eq.trajectories}. Therefore, the theorem applies to \textit{all} solutions to \eqref{eq.trajectories}.
\end{rema}

\begin{rema} \cref{theo.smoothness} generalizes one of the main results of \cite{isett22,isett25}. We have decided to state our result in dimension $2$, although our proof could have been written in arbitrary dimension $d\geq 2$ to the price of readapting \cref{prop.system}. Similarly, the restriction to simply connected domains is only for convenience.
\end{rema}

\begin{rema}[Gevrey regularity]
An inspection of our proof reveals the following generalization to Gevrey regularity. Assume that $\Omega$ is in the Gevrey class of index $M > 1$, and that $u$ satisfies the quantitative bounds 
\[
  \|u\|_{L^{\infty}((0,T),C^{1-\varepsilon}_*(\overline{\Omega}))} \lesssim \varepsilon^{-\sigma}, \qquad \text{for all }\varepsilon \in (0,\frac{1}{2}), 
\]
where $\sigma \geq 0$, and $C_*^{1-\varepsilon}$ denotes the Hölder--Zygmund space. Then the trajectories $t\mapsto X_t(x)$ belong to the Gevrey class of index $\max\{2,M\} + \sigma$. This generalizes the results in \cite{gamblin94,Sueur2011}. In order to keep this article reasonably long, the proof of this result is not included.
\end{rema}

The proof of \cref{theo.smoothness} is a consequence of the following regularity result on material derivatives. 

\begin{theo}[Regularity of material derivatives]\label{theo.Dk-regularity}
Let $\Omega \subset \mathbb{R}^2$ be a simply connected smooth bounded domain. Let $k \geq 1$ be an integer, and $\alpha \in (0,1)$ such that $\alpha > \frac{k}{k+1}$. Consider a solution $u$ to \eqref{eq.euler} enjoying regularity $u \in L^{\infty}((0,T),C^\alpha(\overline{\Omega}))$. Then there holds:
\begin{equation}
  \label{eq.Dk-regularity}
  D^k u \in C^{\alpha_k}((0,T)\times \overline{\Omega}), \qquad \alpha_k = (k+1)\alpha - k,
\end{equation}
where $D^k = (\partial_t + u\cdot \nabla)^k$.
\end{theo}

\begin{rema} This is analogous to \cite[Theorem 1.4]{isett22} generalized to bounded domains. Note that the methods in \cite{isett22} heavily rely on Fourier analysis, which are difficult to transfer to bounded domains. The proof of \cref{theo.Dk-regularity} is sensibly different from that of \cite{isett22}.
\end{rema}

Our next result concerns the regularity of the pressure term appearing in \eqref{eq.euler}. 

\begin{theo}[Regularity of the pressure]\label{thm.pressure-reg}
Let $\Omega \subset \mathbb{R}^2$ be a simply connected smooth domain. Let $\alpha \in (0,1)$ and $u$ be a solution to \eqref{eq.euler} enjoying the regularity $u \in L^{\infty}(0,T),C^{\alpha}(\overline{\Omega})$. Then the corresponding pressure $p$ satisfies 
\[
  p \in C^{2\alpha}_{*}([0,T] \times \overline{\Omega}).
\] 
\end{theo}

\begin{rema}[Comparison with \cite{isett22}] This result generalizes \cite[Theorem 1.5]{isett22} in two directions: first by extending the results to smooth bounded domains, whereas \cite{isett22} proves the result in $\mathbb{T}^2$  relying on Fourier theoretic methods; and by removing the $\varepsilon$ loss in \cite{isett22} in which it is proven that $p \in C^{2\alpha-\varepsilon}_*([0,T]\times \mathbb{T}^2)$. 
\end{rema}

\begin{rema}[Regularity in space] The regularity in space has been studied for bounded domains in \cite{DRLS24}: for any $u \in L^{\infty}((0,T),C^{\alpha}(\overline{\Omega}))$ it is shown that the corresponding pressure enjoys the regularity $p \in L^{\infty}((0,T),C^{2\alpha}_*(\overline{\Omega}))$.
\end{rema}

\begin{rema}[Higher order material derivatives of the pressure] 
One can prove a partial counterpart of \cite[Theorem 1.5]{isett22} for the regularity of $D^kp$ when $k\geq 1$. Assuming $u \in L^{\infty}((0,T),C^{\alpha}(\overline{\Omega}))$ with $\alpha > \frac{k+2}{k+3}$ one could prove, using the same techniques as in the proof of \cref{theo.Dk-regularity}, that $D^kp \in C_*^{\beta_k}([0,T]\times \overline{\Omega})$ with $\beta_k= 1 - k(1-\alpha)$.
We have decided not to include such proofs, in order to keep the length of this article under control.
\end{rema}

Our last result concerns analyticity regularity for solutions to \eqref{eq.euler} posed on the torus $\mathbb{T}^2$ and for vorticities in the Yudovich class, that is with $\omega = \curl u \in L^{\infty}$. 

Is it possible to upgrade the smoothness (and Gevrey regularity) of \cref{theo.smoothness} to analyticity of trajectories? We answer this question in the negative. 

Recall that for an initial vorticity $\omega^{\rm in} \in L^{\infty}$, the associated (unique) trajectories $t \mapsto X_t(x)$ have analyticity radius given by the Cauchy formula: 
\[
  \rho(\omega^{\rm in},x) = \left(\limsup_{n\to \infty} \left|\frac{1}{n!}\partial_t^nX_t(\omega^{\rm in},x)\right|^{\frac{1}{n}}\right)^{-1}.
\]
Consider the Banach spaces 
\[
  E_\infty = \{\omega \in L^{\infty}(\mathbb{T}^2) : \int_{\mathbb{T}^2} \omega(x) \,\mathrm{d}x = 0\}, \qquad E_c = \{\omega \in C^0(\mathbb{T}^2) : \int_{\mathbb{T}^2} \omega(x) \,\mathrm{d}x = 0\}.
\]

\begin{theo}[Non analyticity in the Yudovich class]\label{theo.non-analyticity} 
Let $E$ be either $E_\infty$ or $E_c$ endowed with their natural topologies. Then for every $x \in \mathbb{T}^2$ there exists a $G_\delta$ dense set $G_{x} \subset E$ such that
\[
  \rho(\omega^{\rm in},x) = 0, \qquad \text{for all } \omega^{\rm in} \in G_x.
\] 
In other words, for any $\omega^{\rm in} \in G_x$ the trajectory $t \mapsto X_t(\omega^{\rm in},x)$ is not analytical at $t=0$.
\end{theo}

\subsection{Smoothness and analyticity of trajectories for the Euler equations}

An important feature of the incompressible Euler equations is that low eulerian regularity can coexist with smooth lagrangian regularity. In fact, writing $D=\partial_t + u \cdot \nabla$ for the material derivative associated with the divergence-free velocity field $u$, and denoting $X_t(x)$ for the corresponding particle trajectory issued from $u$ starting at $x$, there holds for all $n\geq 1$,
\[
  \frac{\mathrm{d}^{n}}{\mathrm{d}t^n} X_t(x) = D^{n-1}u(t,X_t(x)). 
\] 
The time regularity of $X_t(x)$ is therefore closely related to the time-space regularity of the iterated material derivatives $D^ku$. 

It is a surprising fact that the structure of the Euler equations allows controlling Hölder regularity of iterated material derivatives without requiring increasingly Hölder regularity on $u$ itself. Results in this direction were obtained by \cite{Chemin1991,Chemin1992}, in which smoothness of solutions was established requiring only $u\in L^{\infty}((0,T),C^{1+}(\mathbb{R}^2))$ regularity. The proof relies on paradifferential techniques. We refer also to \cite{chemin95} for exposition. Analyticity of the trajectories was later obtained in \cite{gamblin94} and \cite{Serfati1995Smooth}. We also refer to \cite{Shnirelman2015}, in which analyticity of the trajectories has been obtained by geometrical means and to \cite{ZheligovskyFrisch2014} in which a Lagrangian approach is employed, and to \cite{ConstantinVicolWu2015} for an approach which applies to related incompressible models. See also \cite{ConstantinKukavicaVicol2016}. Smoothness and analyticity of particle trajectories for stationary solutions to the $2d$ Euler equations was also derived in \cite{Nadirashvili2013}. 

Smoothness of trajectories has been obtained in smooth bounded domains in \cite{Kato2000}. The proof relies on the derivation of boundary elliptic systems satisfied by the material derivatives of the velocity field at any order. These ideas were later developed in \cite{GlassSueurTakahashi2012} to obtain analyticity of the trajectories in the case of analytical boundaries. Methods akin to \cite{Serfati1995Smooth} were also used \cite{BesseFrisch2017}. 
In dimension two, due to the transport structure of the vorticity, a natural class of unique solutions to \eqref{eq.euler} is the class of bounded vorticities, i.e. the Yudovich class (for which the velocity logarithmically fails to be $C^1$). Smoothness of trajectories in the Yudovich class has been obtained in \cite{Chemin1991,Serfati1995Structures}. More is true: Gevrey regularity has been shown \cite{gamblin94}. These results were successfully extended to bounded domains \cite{Sueur2011} by carefully applying methods of \cite{Kato2000}. 
The question of whether smoothness of the trajectories in the Yudovich class can be upgraded to analyticity has been explicitly raised in \cite[Remark 2.7]{DrivasElgindi2023}. The present article proves that non-analyticity of trajectories is in fact the generic behavior.

In the phenomenological theory of turbulence developed by Kolmogorov in 1941, velocity fluctuations at a scale $\ell$ are expected to satisfy $\delta_\ell u \sim (\varepsilon \ell)^{\frac{1}{3}}$, in which $\varepsilon$ is the energy dissipation rate. The theory predicts that, in a suitable averaged sense,  
\[
  \langle|u(t,x+\ell)-u(t,x)|^p\rangle^{\frac{1}{p}} \sim \varepsilon^{\frac{1}{3}}|\ell|^{\frac{1}{3}}.
\]

More generally, assume that $u$ has a prescribed spatial Hölder regularity $\alpha \in (0,1)$, so that $\delta_{\ell}u \sim \ell^\alpha$. The associated eddy turnover time is given by $\tau_\ell \sim \frac{\ell}{\delta_\ell u} \sim \ell^{1-\alpha}$ whereas the same eddy is translated by the background flow in times of order $\frac{\ell}{U_0} \ll \tau_\ell$. This means that the evolution of small-scale structure is much slower than their transport by the large-scale flow. Since $\ell \sim \tau^{\frac{1}{1-\alpha}}$, it is expected that $u(t,X_t(x))$ has fluctuation on time-scales of order $\ell^{\alpha} \sim \tau^{\frac{\alpha}{1-\alpha}}$. This suggests that $\partial_t X_t(x) = u(t,X_t(x)) \in C_t^{\frac{\alpha}{1-\alpha}}$ and therefore $X_t(x) \in C_t^{\frac{1}{1-\alpha}}$. In the case of Kolmogorov's scaling, i.e. $\alpha = \frac{1}{3}$, this predicts $X_t(x) \in C_t^{\frac{3}{2}}$, which is consistent with the Richardson dispersion predictions.

Recently, a systematic approach has been developed to investigate regularity of the trajectories associated to a low regularity velocity field $u\in L^{\infty}((0,T),C^{\alpha}(\mathbb{T}^d))$ when $\alpha <1$. Relying again on paradifferential calculus, the results obtained in \cite{isett22,isett25}, and later generalized to the viscous case \cite{Chang2026}, culminate in the proof that \textit{any} associated trajectory\footnote{which may not be unique!} $t\mapsto X_t(x)$ belongs to $C_t^{\frac{1}{1-\alpha}}$. As a corollary,  smoothness of trajectories is obtained for $u\in L^{\infty}((0,T),C^{1^-}(\mathbb{T}^d))$, a result is in fact already contained in \cite{gamblin94}, and which this article generalizes to bounded domains. Note that in order to reach the full results obtained in \cite{isett22,isett25}, i.e. the regularity for fixed $\alpha<1$, a careful regularity study of the iterated material derivatives of $u$ is carreid, and requires clever approximation of the flow by a coarse-scale flow.

In bounded domains, generalizing \cite{isett22,isett25} is made difficult because paradifferential methods are difficult to generalize to bounded domains. As a first step, consider the second derivative of the flow $X^{''}_t(x)=Du(t,X_t(x))=-\nabla p(t,X_t(x))$, so that its regularity is deduced from that of $p$. Therefore, the regularity of the pressure is a crucial first step, and this already plays a central role in \cite{isett22}. Using purely physical space methods, the double Hölder regularity of the pressure $p \in C^{2\alpha}_{t,x}([0,T]\times \mathbb{T}^d)$ was re-derived in \cite{ColomboDeRosa2020,ColomboDeRosaForcella2020} which opened the way to the bounded domain case \cite{DeRosaLatoccaStefani2023,BardosTiti2022,BardosBoutrosTiti2025}, although not reaching the exact double Hölder regularity. By readapting the paradifferential approach with geometrically designed changes of variables and careful extensions to $\mathbb{R}^2$, the full double Hölder regularity (in space) was obtained in \cite{DRLS24}. The present article complement these results by establishing the corresponding regularity in space-time. 

\subsection{Main ideas and plan of the article}

We motivate the proofs of this article and provide some heursitcs justifications. Note that more heuristic justifications are provided in the core of the proofs in the next sections.

\subsubsection{Smoothness of trajectories}

The approach to smoothness of trajectories that is used in this article is based on time-space regularity of the material derivatives $D^ku$. Our first task is therefore to prove $u_k:=D^ku \in C^{\alpha_k}_{t,x}$. As a first step we prove $u_k \in L^{\infty}_tC^{\alpha_k}_x$ in \cref{sec.space-reg}.

The starting point to proving such regularity, is a derivation of an elliptic system satisfied by $u_k:=D^ku$, which is greatly inspired by \cite{Kato2000} and which makes a proof by induction on $k\geq 1$ possible, see \cref{prop.system}. A key point is that the source term of this $\di$-$\curl$ elliptic system on $u_k$ can be written with terms of the form 
\[
  J(u_i^\ell,u_j^m), \qquad i+j=k-1, 
\]
where $J(f,g)=\partial_1f\partial_2g-\partial_2f\partial_1g$ is studied in \cref{sec.technical} and enjoys regularity transferance, in the sense that acts continuously as a map $C^{\beta}\times C^{\gamma} \to C^{\beta+\gamma-2}$ as soon as $\beta + \gamma > 1$, see \cref{lem.algebraic.J} and \cref{prop.derivative-exchange}, which are classical and follow from \cite{Bony1981,Young1936}. 
Then, using $\alpha_i + \alpha_j = 1 + \alpha_k$ it follows that $J(u_i^\ell,u_j^m) \in C^{\alpha_{k-1}}$ and the regularity of $u_k$ may be obtained from regularity estimates. Since this regularity transfer works in the interior, we extend $u_k$ to $\mathbb{R}^2$ as a function $U_k$ with the same regularity. Then we solve the elliptic equation in $\mathbb{R}^2$ and compare $u_k$ to $U_k$. Note that interestingly, the considered extensions need not satisfy the Euler equations.

A key difficulty with this approach lies in the fact that the elliptic system is supplied with a normal trace boundary condition of the form $u_k \cdot \nu \vert_{\partial\Omega} = H_k[u_0, \dots, u_{k-1}]$. However, even if we expect to obtain that $u_k$ is continuous (because $\alpha_k >0$), and that the boundary data $H_k[u_0, \dots, u_{k-1}]$ is continuous, our derivation of this boundary condition can only be justified in a weak sense because \textit{a priori} $u_k$ has $C^{\alpha_{k-1}-1}_*$ regularity, which is distributional. This weak sense is described in \cref{prop.system} and complemented with equivalence with Green normal trace in \cref{app.traces} as soon as one can prove Lebesgue integrability for $u_k$. Checking this Lebesgue regularity is the content of \cref{lem.elliptic,lem.remainder-pro}.

The condition $\alpha_k >0$ is critical in the methods developed in this article at least in two places: for the regularity transfer property of $J$; and for the boundary data problem explained above. 

Next, in \cref{sec.time-reg} we prove time regularity for $D^ku$. A typical strategy could be to use the equation satisfied by $u_k$ and interpolate space regularities for $u_k$ and $\partial_t u_k$, but this turns not to be sufficient. Instead, we use an idea of \cite{isett22}, that consists of considering at a fixed scale the corresponding \text{coarse-flow} and use this flow to follows the particles. In \cite{isett22} this is made precise by considering $\partial_t + u_{\leq N} \cdot \nabla$, where $u_{\leq N}$ is a (smooth) Fourier truncation of $u$, and therefore $u_{\leq N}$ acts like a constant field on a function $f$ localized at scales $\ll \frac{1}{N}$. In the present bounded domain case, we use a different implementation of the same idea.

More precisely, our starting point is the method employed in \cite{ColomboDeRosa2020}, that is considering the equation solved by $v_h(t) = u_k(t+h)-u(t)$. Instead of considering directly this equation, we pullback $v_h$ by the flow of $u(t)$ (actually a smoothed version at scales $h$.) In these coordinates, the lower-order material derivatives enjoy improved time regularity. This is the central point, and this is the content of \cref{lem.improved-reg}. Heuristically, this change of coordinate captures the leading transport displacement that would be responsible for lowering the regularity of $u_k$.
Then the rest of the proof exploits this improved regularity by using this regularity in the elliptic equation satisfied by $v_h$, which have similar structure than that satisfied by the $u_k$.

Importantly, we would like to highlight that in \cite{isett22,isett25}, important parts of the analysis rely on exploiting that the functions $(u,p)$ solve the Euler equations. This provides in fact substantially more information on the dynamics at low regularity, and in particular this is the reason one can obtain the exact regularity $C_t^{\frac{1}{1-\alpha}}$ for the regularity of the trajectories. The present work is in sharp contrast: very few properties of $(u,p)$ are used. Apart from rewriting the equations as elliptic systems on $u_k$, we do not use that $u$ solves the Euler equation, but only use its regularity, and the same for the material derivatives $u_k$.
One could say that smoothness of trajectories at borderline spatial regularity can be understood by a much simpler argument than that proposed in \cite{isett22,isett25}. A drawback of our approach is that we do not obtain the exact regularity $C_t^{\frac{1}{1-\alpha}}$ of the trajectories with only $\alpha$-Hölder velocity fields.

\subsubsection{Time-space regularity of the pressure} 

In \cref{sec.pressure} we study the space-time regularity of the pressure $p$ in \eqref{eq.euler}. 
We recall that the spatial regularity $p\in L^{\infty}((0,T),C^{2\alpha}_*(\overline{\Omega}))$ has been obtained in \cite{isett22} and later in \cite{ColomboDeRosa2020} for the case $\Omega=\mathbb{T}^2$ and in \cite{DRLS24} in the case of bounded domains. Therefore, the proof of \cref{thm.pressure-reg} reduces to proving time regularity.
In \cite{ColomboDeRosa2020,isett22}, almost double space-time regularity $p \in C^{2\alpha-\varepsilon}_*([0,T]\times \mathbb{T}^2)$ is also obtained. The present article improves this result to arbitrary smooth bounded domains, and also removes the $\varepsilon$-loss, i.e. we prove $p\in C^{2\alpha}([0,T]\times\overline{\Omega})_*$ for all $\alpha \in (0,1)$. 

The starting point of the proof is to consider the elliptic PDE satisfied by the difference $p(t+h)-p(t)$ (or the order two difference $\Delta_h^2p(t)=p(t+h)-2p(t)+p(t-h)$) used in \cite{ColomboDeRosa2020}. 
In order to remove the $\varepsilon$ regularity loss, we introduce a two-scale approximation procedure. First, as in \cite{ColomboDeRosa2020} we introduce a mollification at scale $h$ of $p_h=p(t+h)-p(t)$. Then, also as in \cite{ColomboDeRosa2020} we use representation of $p_h$ using Neumann kernels. Then we regularize these kernels and decompose in dyadic blocks at distances $r \gtrsim h$ from the point $x$, which is particularly adapted to estimating the kernel. Then we mollify the Euler equation at a finer scale $\ell\sim h^{1+\frac{\alpha}{2}}$. The mollification error in the quadratic terms is therefore of order $\ell^{2\alpha}$ on each dyadic block, and hence summed on approximately $|\log h|$ scales, giving a total error of order $\ell^{2\alpha}(1+|\log h|)$. The logarithm is absorbed by our choice of $\ell$, while $\ell$ is still large enough to control the derivative terms in the mollified equations (and this balance is responsible for the precise choice of $\ell$). Note that both in \cite{isett22} and \cite{ColomboDeRosa2020} the $\varepsilon$-loss stems from estimating an order zero operator in $L^{\infty}$. For instance in \cite{ColomboDeRosa2020} elliptic regularity is used in $C^{\varepsilon}$ because it does not work in $L^{\infty}$, but this loss could be avoided by working in $C^0_*$ instead. Our method relies on a second scale can be viewed as a physical implementation of the Fourier theoretic version of the elliptic regularity in $C^0_*$. 

The resulting interior estimate for $\Delta_h^2p$ then extends up to the boundary by using the already known double Hölder spatial regularity. 
We have also included \cref{sec.pressure-eq} which establishes in appropriate regime the equivalence between the pressure equation derived in \cite{DRLS24} and \cite{BardosBoutrosTiti2025}.

\subsubsection{Non-analyticity in the Yudovich class}

In order to investigate time-analyticity in the Yudovich class, which is the content of \cref{sec.yudovich}, our starting point is the case study of one of the simplest example in this class: the Bahouri--Chemin stationary solution \cite{BahouriChemin1994} on $\mathbb{T}^2$, which is given in vorticity by $\omega(x,y)=\operatorname{sgn}(x)\operatorname{sgn}(y)$. The main observation is \cref{prop.BC-radius}, which states that the particle trajectory issued from the point $(r,r)$ is analytic in time with radius of convergence shrinking as $r\to 0$, in fact $\rho_r \lesssim |\log r|^{-1} \to 0$. A key computation is the fact that the associated stream function, which dictates the particle flow satisfies, modulo real analytical functions, see \cref{lem.BC-properties}: 
\[
  \partial_{xy}^2\psi(x,y) \approx \log (x^2+y^2). 
\]
Considering real valued trajectories $(x(t),y(t))$ could \textit{a priori} remain analytical as long as $(x,y)$ avoids the only singularity of $(x,y) \mapsto \log(x^2+y^2)$ in the real plane: $x=y=0$. However, real analyticity is better understood in complex variables, as this is for instance done in \cite{Serfati1995Holomorphie,Serfati1995Structures}. In fact the radius of analyticity of the trajectory is the same as the function defined for $t\in \mathbb{C}$. One is therefore lead to consider the Holomorphic version of the ODE defining $(x(t),y(t))$ (therefore for $t \in \mathbb{C}$). The next crucial observation is that the function  $(x,y) \mapsto \log(x^2+y^2)$ has much more singularities on $\mathbb{C} \times \mathbb{C}$. Any $(x,y)=(x,ix)$ is one. In order to capture these singularities, consider purely imaginary times $t=i\tau$, $\tau \in \mathbb{R}$, and change variables $(x,y) \mapsto (Q,P)$, so that the singularities $\{x^2+y^2 = 0 \}$ is mapped to $\{QP=0\}$, the corresponding trajectory $(x(\tau),y(\tau))$ solves the following Hamiltonian ODE: 
\[
  \begin{array}{rcl}
  \dot Q &=& \partial_P H(Q,P) \\ 
  \dot P &=& - \partial_Q H(Q,P), 
  \end{array}
\] 
with $(Q(0),P(0))=(r,r)$ and explicit $H(Q,P)$ which involves $\log QP$. This simple ODE is studied by elementary means, and it is shown that $(x(\tau),y(\tau))$ exits the first quadrant $\{Q>0, P>0\}$ in time $\tau_r \sim |\log r|^{-1}$, therefore reaching singularities of the $\log$ and proving that the claimed bound for the radius of analyticity. 

The second ingredient of the proof is an abstract Baire category argument, see \cref{prop.baire}, which is very much in the spirit of the Pringsheim theorem \cite{Pringsheim1893,Boas1935}, which reduces real analyticity of smooth functions on an interval to uniform positive lower bounds on the radius of convergence of the Taylor series.
The proof of such results rely on Baire category arguments. An important precedent to \cref{prop.baire} is \cite{BochnakSiciak1971Analytic,BochnakSiciak1971Polynomials} where it is proven that a series of continuous homogeneous polynomials $\sum P_n(\omega,x)$ converges for all sufficiently small multiples of each vector $\omega$ in a Banach space $E$, then it converges uniformly on a small ball centered at the origin. A direct proof of this alternative is provided in \cref{lem.alte}: on a Banach space, either the radius of convergence of $\sum P_n(\omega)t^n$ is uniformly lower bounded, or the set of $\omega$ such that this radius is zero is a dense $G_\delta$ set.

In our case, the coefficients $P_n(\omega^{\rm in},x) = \frac{1}{n!}\partial_t^n X_t(\omega^{\rm in},x)\big|_{t=0}$ are polynomial and depend continuously on $\omega$ in the appropriate sense, which in conjunction with \cref{prop.BC-radius} implies \cref{theo.non-analyticity}. It is therefore surprising that generic non analyticity of the trajectories in the Yudovich class is a purely abstract consequence of the non-uniform analyticity of the trajectories for a single example in the Yudovich class.

\subsection{Notations}

We use subscripts $t$ and $x$ to distinguish time and space regularities. For instance $L^{\infty}_tC^s_x$ stands for $L^\infty((0,T),C^s(\overline{\Omega})$.

We use Einstein summation of repeated indices $a_ib^i=\sum_{i=1}^2 a_ib^i$, and set 
\[
  \nabla^\perp =(-\partial_2,\partial_1), \qquad \curl v = \partial_1 v^2 - \partial_2 v^1, \qquad (\nabla v)_{ij}=\partial_jv^j.
\]
We also use $(a\otimes b)^{ij}=a^ib^j$, $(\di F)^i=\partial_jF^{ji}$ and $A:B=A_{ij}B^{ij}$. 

We use the material derivative notation $Df=\partial_t f + u\cdot \nabla f = \partial_t f + \di (fu)$, which stems from using incompressibility of $u$. 

The function $\rho$ is the signed distance to $\partial\Omega$, taking negative values in the interior of $\Omega$. When this notation is used, it is explicitly recalled. The unit outward normal to the boundary is $\nu$. 

Fix a radial cutoff $\chi \in C^{\infty}_c(\mathbb{R}^2)$ equal to one on $B(0,1)$, supported in $B(0,2)$. Denote $\mathbf{P}_{\leq 1} = \chi(D_x)$ the low frequency projection, and for $N\in 2^{\mathbb{N}}$, $N\geq 1$, 
\[
  \mathbf{P}_N = \chi(N^{-1}D_x) - \chi(2N^{-1}D_x), \qquad f_N := \mathbf{P}_Nf, 
\]
where $D_x = i \nabla_x$. In particular
\[
  f = \sum_{N\geq 1} f_N,  
\]
where we use the convention $f_1=\mathbf{P}_{\leq 1}f$. 

For dyadic frequencies $L$ and $M$ we write $L\sim M$ if they are comparable up to a fixed numerical factor, and denote $L\ll M$ when  the separation exceeds this fixed numerical factor. 

The space $C^s_*(\mathbb{R}^2)$ is the completion of smooth functions under the norm 
\[
  \|f\|_{C^s_*(\mathbb{R}^2)} = \sup_{N\geq 1} N^s \|\mathbf{P}_Nf\|_{L^{\infty}(\mathbb{R}^2)}. 
\]
On the torus we use the same definition with the corresponding Fourier series smooth truncation instead of the Fourier transform smooth truncations. On an open set $\Omega$, the space $C^s_*(\Omega)$ is the restriction space with norm 
\[
  \|f\|_{C^s_*(\Omega)} = \inf_{F\vert_{\Omega} = f} \|F\|_{C^s_*(\mathbb{R}^2)}.
\] 
For $s>0$, its elements have continuous representative to $\overline{\Omega}$, and also write $C^s_*(\overline{\Omega})$. 

When $s>0$ is not an integer we have in fact $C^s_*=C^{\lfloor s \rfloor, s-\lfloor s \rfloor}$ with equivalent norms, either in the case of the torus, the Euclidean space or smooth bounded domains.

We will also use the finite difference characterization of the space $C^s_*$. Writing 
\[
  \delta_h^2f(x)=f(x+h)- 2f(x) + f(x-h), 
\]
for $0<s<2$ the following holds: the norm 
\[
  \|f\|_{L^{\infty}(\mathbb{R}^2)} + \sup_{0<|h|<1} \frac{\|\delta_h^2f\|_{L^{\infty}(\mathbb{R}^2)}}{|h|^s}
\]
is equivalent to the previously introduced norm for $C^s_*(\mathbb{R}^2)$. On smooth bounded domains the analogous norms require that the points $x$ and $x\pm h$ belong to $\overline{\Omega}$, but remains valid. 

For a Banach space $X$ and $0<s<2$, the space $C^s_*([0,T],X)$ is endowed with the corresponding norm using the norm $\|\cdot\|_X$ on the finite differences of order two. In particular, we use 
\[
  \|f\|_{C^s_*([0,T]\times \overline{\Omega})} \sim \|f\|_{L^\infty((0,T),C^s_*(\overline{\Omega}))} + \|f\|_{C^s_*([0,T],L^{\infty}(\overline{\Omega}))}.
\]

Finally, we say that $\eta \in C^{\infty}_c((a,b))$ is a \textit{standard mollifier} if $\eta \geq 0$ and has integral one. In case we don't specify further, $\eta_\varepsilon$ stands for $\eta_\varepsilon = \varepsilon^{-2}\eta(\varepsilon^{-1}\cdot)$. 

\section{Premilinary estimates}
\label{sec.technical}

\subsection{A divergence structure}

In our rewriting of the elliptic system satisfied by $D^ku$, we will encounter the following bilinear operator $J$ defined for smooth $f$ and $g$ by 
\begin{gather}\label{def-J}
  J(f,g)=\partial_1 f \partial_2g - \partial_2 f \partial_1g = \det \begin{bmatrix}
    \partial_1 f & \partial_2 f \\ \partial_1 g & \partial_2 g
  \end{bmatrix}. 
\end{gather}
A straightforward computation reveals that $J$ enjoys a useful algebraic structure, which will turn out to be responsible for regularity transfer between $f$ and $g$.

\begin{lemm}[Divergence structure for $J$]\label{lem.algebraic.J} 
For all $f, g \in C^{\infty}(\overline\Omega)$ there holds 
\[
  J(f,g) =  \di (g\nabla^\perp f) = - \di (f\nabla^\perp g).
\]
\end{lemm}

The key regularity transfer result is the following.

\begin{prop}\label{prop.derivative-exchange}
Let $\beta, \gamma \in (0,1)$ such that $\beta + \gamma > 1$. Then, for all $f,g \in C^\infty(\mathbb{R}^2)$, there holds 
\begin{equation}
  \label{eq.reg-lemma}
  \|J(f,g)\|_{C^{\beta + \gamma-2}_*(\mathbb{R}^2)} \lesssim \|f\|_{C_*^{\beta}(\mathbb{R}^2)} \|g\|_{C_
  *^{\gamma}(\mathbb{R}^2)}.
\end{equation}
\end{prop}

\begin{rema}
In particular, even if the two products appearing in $J(f,g)$ may not be well-defined individually at this level of regularity, their difference has a canonical meaning whenever $\beta + \gamma >1$. Note that the implicit constant can be computed to be bounded by $C(\frac{1}{1-\beta} + \frac{1}{\gamma -1} + \frac{1}{\beta+\gamma-1})$, which is useful for the Gevrey computations.
\end{rema}

\begin{proof}
We use the Littlewood--Paley decomposition $f=\sum_{L \in 2^\mathbb{N}} f_L$ and $g=\sum_{M \in 2^\mathbb{N}} g_M$. Let $L, M, N$ be dyadic integers. We write
\begin{align*}
    \mathbf{P}_NJ(f,g) &= \sum_{\substack{L\sim M \\ L \gtrsim N}} \mathbf{P}_NJ(f_L,g_M) + \sum_{L\ll M \sim N} \mathbf{P}_NJ(f_L,g_M) + \sum_{M\ll L \sim N} \mathbf{P}_NJ(f_L,g_M) \\ 
    &= I_1 + I_2 + I_3.
\end{align*}
Since $J(f_L,g_M) = \di (g_M\nabla^\perp f_L)$ we can bound 
\begin{multline*}
  \|I_1\|_{L^{\infty}} \leq \sum_{\substack{L\sim M \\ L \gtrsim N}} \|\mathbf{P}_N\di (g_M\nabla^\perp f_L)\|_{L^{\infty}} 
  \lesssim N\|f\|_{C_*^\beta}\|g\|_{C_*^{\gamma}} \sum_{\substack{L\sim M \\ L \gtrsim N}} L^{1-\beta}M^{-\gamma} \\ \lesssim N^{2-\beta-\gamma} \|f\|_{C_*^\beta}\|g\|_{C_*^{\gamma}}.
\end{multline*}
The term $I_2$ is treated the same way using $J(f_L,g_M)=\di(g_M\nabla^\perp f_L)$, and the term $I_3$ is handled using $J(f_L,g_M)=-\di(f_L\nabla^\perp g_M)$ which yields   
\[
  \|I_3\|_{L^{\infty}} \lesssim N \|f\|_{C_*^\beta}\|g\|_{C_*^{\gamma}}\sum_{M\ll L \sim N} L^{-\beta}M^{1-\gamma} \lesssim  N^{2-\beta-\gamma}\|f\|_{C_*^\beta}\|g\|_{C_*^{\gamma}}.
\]
The proof follows by combining these estimates. 
\end{proof}

Because we will work with \textit{a priori} distributional regularity vector fields $D^ku$, we will need to extend the validity of \cref{lem.algebraic.J} to rougher functions, and understand the action of $D$ defined in its conservative form by $Df= \partial_tf + \di(uf)$. 
Our main tool that will be used to transfer regularity from a term to another is the following.

\begin{lemm}\label{lem.commutation}
Let $\alpha \in (0,1)$, and let $u \in L^{\infty}((0,T),C^{\alpha}(\overline{\Omega}))$ be a divergence-free vector field. Consider also some functions $f \in L^{\infty}((0,T),C^{\beta}(\overline{\Omega}))$ and $g \in L^{\infty}((0,T),C^{\gamma}(\overline{\Omega}))$ for some $\beta, \gamma \in (0,1)$, which are scalar or vector-valued depending on the identities under consideration.
\begin{enumerate}[(i)]
  \item The bilinear form $J$ extends continuously to $C^{\beta}(\overline\Omega) \times C^\gamma(\overline{\Omega}) \to C^{\beta + \gamma -2}_*(\overline{\Omega})$ provided $\beta + \gamma >1$. 
  \item If $\alpha + \beta >1$ then there holds in $\mathcal{D}'((0,T) \times \Omega)$: 
\begin{equation}
  \label{eq.commute-D-div}
  \di(Df)=D(\di(f)) - J(u^1,f^2) - J(f^1,u^2),
\end{equation}
\begin{equation}
  \label{eq.commute-D-curl}
  \curl(Df) = D(\curl(f)) + J(u^1,f^1) + J(u^2,f^2).
\end{equation}
  \item Assume further that $Df \in L^{\infty}((0,T),C^{\alpha + \alpha - 1}(\overline{\Omega}))$, $Dg \in L^{\infty}((0,T),C^{\alpha + \gamma - 1}(\overline{\Omega}))$ and $\alpha + \beta + \gamma > 2$. Then there holds in $\mathcal{D}'((0,T) \times \Omega)$: 
  \begin{equation}
  \label{eq.commute-D-J}
    DJ(f,g) = J(Df,g) + J(f,Dg),
  \end{equation}
\item Assume that $\alpha + \beta >1$, $\alpha + \gamma >1$ and that $Df, Dg \in L^{\infty}((0,T)\times \Omega)$. Then there holds in $\mathcal{D}'((0,T)\times \Omega)$: 
\[
  D(fg) = fDg + gDf.
\]
\end{enumerate}
\end{lemm}

\begin{rema}
The Leibniz identity \eqref{eq.commute-D-J} is specific to dimension $2$ and a consequence of the divergence-free nature of $u$.
\end{rema}

\begin{proof}
We will use the following approximation estimates for $\phi \in L^{\infty}_tC^s$. Write 
\[
  D_\varepsilon \phi_\varepsilon = (D\phi)_\varepsilon + r_\varepsilon[\phi], 
\]
in which
\[
  r_\varepsilon[\phi] = \di(u_\varepsilon \phi_\varepsilon - (u\phi)_\varepsilon).
\]
We use that $u$ is divergence to write 
\[
  r_\varepsilon[\phi](t,x) = \int_{\Omega} \nabla\eta_\varepsilon(x-y) \cdot (u_\varepsilon(t,x) - u(t,y))(\phi(t,y)-\phi(t,x)) \mathrm{d}y.
\] 
It follows that if $\phi \in L^{\infty}((0,T),C^s(\overline{\Omega}))$ for some $s\in (0,1)$, then (see for instance \cite{ConstantinETiti1994}):
\begin{equation}
  \label{eq.remainder-estimate}
  \|r_\varepsilon[\phi]\|_{L^{\infty}(A_{\varepsilon})} \lesssim \varepsilon^{\alpha + s - 1} \|u\|_{L^{\infty}_tC^{\alpha}_x}\|\phi\|_{L^{\infty}_tC^{s}_x},   
\end{equation}
in which 
\[
  A_\varepsilon= (0,T) \times \Omega_\varepsilon = (0,T) \times \{x \in \Omega : \operatorname{dist}(x,\partial\Omega) > \varepsilon\}.
\]

\textit{(i)} We extend $J$ to non-smooth $f \in C^{\beta}(\Omega)$ and $g \in C^{\gamma}(\Omega)$ by the formula $J(f,g):=\di (g\nabla^\perp f)$. Since $\nabla^\perp f \in C^{\beta-1}_*(\overline\Omega)$ is well-defined and $\beta+\gamma -1 > 0$, the product $g\nabla^\perp f$ is well-defined, so that the claimed continuity property follows from \cref{prop.derivative-exchange} by extending $f$ and $g$ to $\mathbb{R}^2$.

\medskip 
\noindent \textit{(ii)} First, note that in view of (\textit{i}) and the conservative definition of $D$, all terms appearing in \eqref{eq.commute-D-div} and \eqref{eq.commute-D-curl} are well-defined. Note also that the identities for smooth vector fields stem from direct computations. 
Now, we regularize the considered functions in the spatial variable only, and use that the commutation identities we want to prove hold in the sense of distributions because time regularity is not required to commute $\partial_t$ and $\di$ or $\curl$.  
Therefore, we consider standard mollification kernel $\eta_\varepsilon$ and associated $\phi_\varepsilon=\eta_\varepsilon *_x \phi$. 
Define 
\[
  D_\varepsilon = \partial_t + u_\varepsilon \cdot \nabla.
\] 
The computations on smooth vector fields give 
\[
  \di(D_\varepsilon f_\varepsilon) = D_\varepsilon(\di f_\varepsilon) - J (u_\varepsilon^1, f^2_\varepsilon) - J(f_\varepsilon^1,u^2_\varepsilon), 
\]
and
\[
  \curl(D_\varepsilon f_\varepsilon) = D_\varepsilon(\curl f_\varepsilon) + J(u_\varepsilon^1,f_\varepsilon^1) + J(u_\varepsilon^2,f_\varepsilon^2).
\]
It remains to pass to the limit $\varepsilon \to 0$. To this end, fix $\alpha' \in (0,\alpha)$  and $\beta' \in (0,\beta)$ such that $\alpha'+\beta'>1$. Now, the sequences $u_\varepsilon$ and $f_\varepsilon)$ converge locally in space and uniformly in time in the spaces $C^{\alpha'}$ and $C^{\beta'}$ respectively.

We write
\[
  D_\varepsilon f_\varepsilon = \partial_t f_\varepsilon + \di(f_\varepsilon u_\varepsilon),
\]
and obtain that $D_\varepsilon f_\varepsilon \to Df$ in the sense of distributions.

The terms involving $J$ are handled using  (\textit{i}). For the term $D_\varepsilon(\di f_\varepsilon)$, write 
\[
  D_\varepsilon(\di f_\varepsilon) = \partial_t \di f_\varepsilon + \di (u_\varepsilon\di f_\varepsilon),
\]
and pass to the limit in the nonlinear term using the continuity of the product as an operator $C^{\alpha'} \times C^{\beta'-1} \to C^{\beta'-1}$, which holds since $\alpha'+\beta' > 1$. 

The term $D_\varepsilon(\curl f_\varepsilon)$ is handled similarly. 

\medskip 
\noindent \textit{(iii)} Similarly to (\textit{ii}), all the terms appearing in \eqref{eq.commute-D-J} are well-defined. Note that compared to (\textit{ii}), the time product rules are justified because our regularity assumptions on $Df$ and $Dg$. Indeed,
\[
  \partial_t f_\varepsilon = (Df)_\varepsilon - \di (uf)_\varepsilon, 
\]
and similarly for $g_\varepsilon$, which gives $f_\varepsilon, g_\varepsilon \in W^{1,\infty}((0,T),C^m(K))$ for every $K \Subset \Omega$ and any $m\geq 1$, therefore justifying the following computation:
\begin{align*}
  D_\varepsilon J(f_\varepsilon,g_\varepsilon) & = J(D_\varepsilon f_\varepsilon,g_\varepsilon) + J(f_\varepsilon,D_\varepsilon g_\varepsilon) \\ 
  & = J((Df)_\varepsilon, g_\varepsilon) + J(f_\varepsilon,(Dg)_\varepsilon) + J(r_\varepsilon[f],g_\varepsilon) + J(f_\varepsilon,r_\varepsilon[g]).
\end{align*}
As $\varepsilon \to 0$, two first terms tend to $J(Df,g) + J(f,Dg)$ in $\mathcal{D}'((0,T)\times \Omega)$ by virtue of (\textit{i}).  
For the two last terms we use the algebraic structure of $J$ to write
\[
  J(r_\varepsilon[f],g_\varepsilon) + J(f_\varepsilon,r_\varepsilon[g]) = -\di(r_\varepsilon[f]\nabla^\perp g_\varepsilon) + \di(r_\varepsilon[g]\nabla^\perp f_\varepsilon).
\]
Using \eqref{eq.remainder-estimate} tovether with the estimates
\[
  \|\nabla f_\varepsilon\|_{L^{\infty}(A_\varepsilon)} \lesssim \varepsilon^{\beta-1}\|f\|_{L^{\infty}_tC^\beta_x}, \qquad \|\nabla g_\varepsilon\|_{L^{\infty}(A_\varepsilon)} \lesssim \varepsilon^{\gamma-1}\|g\|_{L^{\infty}_tC^\gamma_x},
\]
we obtain 
\[
  \|r_\varepsilon[f]\nabla^\perp g_\varepsilon \|_{L^\infty} + \|r_\varepsilon[g]\nabla^\perp f_\varepsilon \|_{L^\infty} \leq C \varepsilon^{\alpha + \beta + \gamma-2},
\]
which vanish as $\varepsilon \to 0$ in view of our assumptions. This shows that 
\[
  J(r_\varepsilon[f],g_\varepsilon) + J(f_\varepsilon,r_\varepsilon[g]) \underset{\varepsilon\to 0}{\longrightarrow} 0, \qquad \text{in } \mathcal{D}'(\Omega).
\]
The conclusion now follows by also using that 
\[
  D_\varepsilon J(f_\varepsilon,g_\varepsilon) = \partial_tJ(f_\varepsilon,g_\varepsilon) + \di(u_\varepsilon J(f_\varepsilon,g_\varepsilon)) \underset{\varepsilon\to 0}{\longrightarrow} DJ(f,g). 
\]

\medskip 
\noindent \textit{(iv)} Using the same spatial mollification as above and the same justifications for the temporal product rule, we obtain
\[
  D_\varepsilon(f_\varepsilon g_\varepsilon) = f_\varepsilon D_\varepsilon g_\varepsilon + g_\varepsilon Df_\varepsilon + f_\varepsilon(Df)_\varepsilon + g_\varepsilon(Df)_\varepsilon + g_\varepsilon r_\varepsilon[f] + f_\varepsilon r_\varepsilon[g]. 
\]
In order to pass to the limit $\varepsilon \to 0$ we bound the two last terms using \eqref{eq.remainder-estimate}: 
\[
  \|g_\varepsilon r_\varepsilon[f]\|_{L^{\infty}} + \|f_\varepsilon r_\varepsilon[g]\|_{L^{\infty}} \lesssim \varepsilon^{\alpha + \beta - 1} + \varepsilon^{\alpha + \gamma - 1}, 
\]
which vanishes as $\varepsilon \to 0$ because of our assumptions. Passing to the limit for the other terms it obtained as above.
\end{proof}

\subsection{A regularity estimate}

\begin{lemm}\label{lem.pseudo}
Let $R>0$ and $s \in (-1,0)$. Then for all $F \in C^s_*(\mathbb{R}^2)$ such that $\operatorname{supp} F \subset B(0,R)$, 
\[
  \|\nabla \Delta^{-1} F \|_{C^{s+1}_*(\mathbb{R}^2)} + \|\nabla \Delta^{-1} F \|_{C^{s+1}_*(\mathbb{R}^2)} \leq C(R) \|F\|_{C^s_*(\mathbb{R}^2)}.
\]
\end{lemm}

\begin{proof}
Using the Littlewood-Paley characterization of $C^s_*(\mathbb{R}^2)$, one has to estimate for all $N\geq 2$ the norm $\|\mathbf{P}_N \nabla \Delta^{-1}F\|_{C^{s+1}_*(\mathbb{R}^2)}$ and the low frequency block $\|\mathbf{P}_{\leq 1} \nabla \Delta^{-1}F\|_{C^{s+1}_*(\mathbb{R}^2)}$. 

The high-frequency contributions are estimated for every $N\geq 2$ as 
\[
  \|\mathbf{P}_N\nabla\Delta^{-1}F\|_{L^{\infty}} \lesssim N^{-1}\|\tilde{\mathbf{P}}_NF\|_{L^{\infty}} \lessapprox N^{-s-1}\|F\|_{C_*^{s}(\mathbb{R}^2)}, 
\]
where $\tilde{\mathbf{P}}_N$ is a slightly enlarged frequency projection. 

For the low Frequencies, consider $\chi_R\in C^{\infty}_t(\mathbb{R}^2)$ which is equal to one on a neighborhood of $B(R)$, so that by assumption $\hat{F}(\xi)=\langle F, \chi_R e^{ix\cdot \xi}\rangle$. Then we bound 
\[
  \|\hat{F}\|_{L^{\infty}(B(0,1))} \leq \|\chi_R\|_{C^1(\mathbb{R}^2)} \|F\|_{C_*^{-1}(\mathbb{R}^2)} \leq C(R)\|F\|_{C^s_*(\mathbb{R}^2)}, 
\]
so that 
\[
  \|\mathbf{P}_{\leq 1}\nabla\Delta^{-1}F\|_{L^{\infty}} \lesssim \int_{|\xi| \lesssim 1} \frac{|\hat{F}(\xi)|}{|\xi|}\,\mathrm{d}\xi \leq C(R)\|F\|_{C_*^s(\mathbb{R}^2)},
\]
which is the required estimate to conclude.
\end{proof}

\subsection{Approximation}

\section{Proof of \cref{theo.Dk-regularity}: regularity in space}
\label{sec.space-reg}

As explained in the introduction, an intermediate goal in the proof of \cref{theo.Dk-regularity} is to obtain space regularity, namely that for all $k\geq 0$ there holds 
\begin{equation}
  \label{eq.space-holder-reg}
  u_k := D^ku \in L^{\infty}((0,T),C^{\alpha_k}(\overline{\Omega})).
\end{equation}
We prove \eqref{eq.space-holder-reg} by induction on $k\geq 0$. Since \eqref{eq.space-holder-reg} holds for $k=0$ by assumption, assume that it holds for all $j<k$, and let us prove that it holds for $u_k$.

Our first step is to obtain the equation satisfied by $u_k$ for $k\geq 1$, following the method in \cite{Kato2000}, but designed for low regularity by rewriting with $J(u_i,u_j)$, and taking into account the proved regularities for the $u_j$, $j<k$.

Let $\rho$ be the signed distance to $\partial\Omega$, taken to be negative in $\Omega$. By smoothness of $\partial\Omega$ it follows that $\rho$ is smooth in a collar of $\partial\Omega$ and satisfies $|\nabla \rho| = 1$ in this collar, and also that $\nabla \rho = \nu$ on $\partial\Omega$.

\begin{prop}\label{prop.system}
Under the above assumptions, the vector field $u_k$ satisfies the elliptic system:
\begin{equation}
  \label{eq.kato-system}
  \begin{array}{rcll}
  \operatorname{div} u_k &=&  F_k(u_0, \dots, u_{k-1}) & \text{ in } \mathcal{D}'((0,T) \times \Omega)\\ 
   \operatorname{curl} u_k &=&  G_k(u_0, \dots, u_{k-1}) & \text{ in } \mathcal{D}'((0,T) \times \Omega) \\ 
   u_k \cdot \nu &=& H_k(u_0, \dots, u_{k-1}) & \text{ on } (0,T) \times \partial\Omega,
  \end{array}
\end{equation}
where
\begin{equation}
  \begin{array}{rcl}
    F_k &=& -\displaystyle\sum_{j=0}^{k-1} \binom{k+1}{j+1} J(u_j^1,u_{k-1-j}^{2}), \\ 
    G_k &=& \displaystyle\sum_{j=0}^{k-2} \binom{k-1}{j+1} \left(J(u^1_j,u^1_{k-1-j})+J(u^2_{j},u^2_{k-1-j})\right),
  \end{array}
\end{equation}
with the convention that $G_1=0$. 

The term $H_k$ is a polynomial in $(u_0, \dots, u_{k-1})$ with smooth coefficients involving the derivatives of the smooth function $\rho$.
Moreover, each of its monomials of partial degrees $(d_0, \dots, d_{k-1})$ in $(u_0, \dots, u_{k-1})$ satisfies $\sum_{j=0}^{k-1}(j+1)d_j = k+1$.

The boundary normal trace is understood in the following collar boundary sense: for every nonnegative $\eta \in C^{\infty}_c((-2,-1))$ with integral one, there holds 
\[
  \langle u_k, \varphi\eta_\varepsilon \circ \rho \nabla\rho \rangle \underset{\varepsilon\to 0}{\longrightarrow} \int_{(0,T)\times \partial\Omega} H_k \varphi \,\mathrm{d}S\mathrm{d}t, \qquad \text{ for all } \varphi \in C^{\infty}_c((0,T)\times \overline{\Omega}),
\]
where $\eta_\varepsilon=\varepsilon^{-1}\eta(\varepsilon^{-1}\cdot)$.
\end{prop}

\begin{rema}
The main difficult for deriving such an elliptic system is in establishing the boundary condition. Indeed, at this stage of the induction we only have distributional regularity for $u_k$ and not even $L^p$ regularity, so that even Green type weak trace \textit{a priori} does not make sense. We refer to \cref{app.traces} for more on that matter. 
\end{rema}

\begin{proof} First, observe that $\di u_1 = \di Du = -2J(u^1,u^2)$ and $G_1=0$.
  
Now for $k\geq 2$ we start from the system satisfied by $u_{k-1}$:
\begin{equation}
  \begin{array}{rcll}
  \operatorname{div} u_{k-1} &=&  F_{k-1}(u_0, \dots, u_{k-2}) & \text{ in } \mathcal{D}'((0,T) \times \Omega)\\ 
   \operatorname{curl} u_{k-1} &=&  G_{k-1}(u_0,\dots,u_{k-2}) & \text{ in } \mathcal{D}'((0,T) \times \Omega) \\ 
   u_{k-1} \cdot \nu &=& H_{k-1}(u_0, \dots, u_{k-2}) & \text{ on } (0,T) \times \partial\Omega.
  \end{array}
\end{equation}
Note that by our induction hypothesis, the boundary condition holds in the classical sense for almost every $t$, since $u_{k-1}$ is continuous in space up to the boundary.

Apply \cref{lem.commutation} to $f=u_{k-1}$, since $\alpha + \alpha_{k-1} - 1 = \alpha_k >0$. We obtain
\[
\begin{array}{rcl}
  \di(u_k) &=& D(\di(u_{k-1})) - J(u^1,u^2_{k-1}) - J(u_{k-1}^1,u^2), \\  
  \curl(u_k) &=& D(\curl u_{k-1}) + J(u^1,u_{k-1}^1) +  J(u^2,u_{k-1}^2).
\end{array}
\] 
It follows that
\[
\begin{array}{rcl}
  F_k &=& DF_{k-1} - J(u^1,u_{k-1}^2) - J(u_{k-1}^1,u^2), \\  
  G_k &=& DG_{k-1} + J(u^1,u_{k-1}^1) +  J(u^2,u_{k-1}^2).
\end{array}
\] 
It therefore remains to compute $DF_{k-1}$ and $DG_{k-1}$, which only requires computing the material derivative of terms of the form $J(u^\ell_i,u^m_j)$ with $i+j=k-2$. Since $\alpha + \alpha_i+\alpha_j-2=\alpha_k >0$, and since 
$Du_i = u_{i+1} \in L^{\infty}_tC_x^{\alpha_j+\alpha-1}$, and $Du_j=u_{j+1} \in L^{\infty}_tC_x^{\alpha_j+\alpha-1}$, another application of \cref{lem.commutation} yields 
\[
  DJ(u_i^\ell,u_j^m) = J(u_{i+1}^\ell,u_j^m) + J(u_i^\ell,u_{j+1}^m).
\]
Combining these identities with Pascal's formula yields the claimed expressions for $F_k$ and $G_k$.

We turn to the boundary equation. We use the convention $H_0=0$, and let $k\geq 1$. Consider the function
\[
  K_{k-1} = \nabla \rho \cdot u_{k-1} - H_{k-1}(u_0, \dots, u_{k-2}), 
\]
defined on a small boundary collar. 
By the induction hypothesis there holds 
\[
  K_{k-1}\vert_{\partial\Omega} = 0, \qquad K_{k-1} \in L^{\infty}((0,T),C^{\alpha_{k-1}}(\overline{\Omega})).
\]
By the Leibniz rule, there holds
\[
  DK_{k-1} = \nabla \rho \cdot u_k - H_k(u_0, \dots, u_{k-1}),
\]
where
\[
  H_k(u_0,\dots, u_{k-1}) = D\left(H_{k-1}(u_0, \dots, u_{k-2})\right) - D\nabla \rho \cdot u_{k-1}.
\]
In particular note that $H_1=-\nabla^2\rho(u,u)$. Applying $D$ to a monomial increases its weighted degree by one, and because
\[
  D\nabla\rho \cdot u_{k-1} = u^i_{j-1}u^j_0\partial_{ij}\rho = \nabla^2\rho(u_0,u_{k-1}),
\]
we obtain by induction that $H_k$ satisfies the claimed properties. 

It remains show that $D_{k-1} \vert_{\partial\Omega} = 0$ in the appropriate weak sense. Since $K_{k-1}$ vanishes on the boundary, we have 
\[
  |K_{k-1}(t,x)| \lesssim |\rho(x)|^{\alpha_{k-1}}, 
\]
and if $\pi(x)$ denotes the orthogonal projection of $x$ on $\partial\Omega$, near the boundary it holds 
\[
  |u(t,x) \cdot \nabla \rho(x)| = |(u(t,x)-u(t,\pi(x)))\cdot \nabla \rho(x)| \lesssim |\rho(x)|^{\alpha}.
\]
Also, we compute for all $\varphi\in C^\infty_c((0,T)\times \overline\Omega)$, 
\[
  \langle DK_{k-1}, \varphi \eta_{\varepsilon}\circ \rho \rangle = - \iint_{(0,T) \times \Omega} K_{k-1}(D\varphi)\eta_\varepsilon \circ \rho \rho \,\mathrm{d}x\mathrm{d}t - \iint_{(0,T) \times \Omega} K_{k-1} \varphi \eta'_\varepsilon \circ \rho u \cdot \nabla \rho \,\mathrm{d}x\mathrm{d}t.
\]
Note that the right-hand side integrals are in fact supported in $(0,T) \times \mathcal{C}_\varepsilon$, with 
\[
  \mathcal{C}_\varepsilon := \{x\in\Omega : \varepsilon \leq |\rho(x)| \leq 2\varepsilon\}, 
\]
which has area $|\mathcal{C}_\varepsilon| \lesssim \varepsilon$. Using also that 
\[
  \|\eta_\varepsilon\|_{L^{\infty}} \lesssim \varepsilon^{-1}, \qquad  \|\eta'_\varepsilon\|_{L^{\infty}} \lesssim \varepsilon^{-2}, 
\]
we obtain 
\[
  |\langle DK_{k-1}, \varphi \eta_{\varepsilon}\circ \rho \rangle| \lesssim \varepsilon^{\alpha_{k-1}} \varepsilon^{-1}\varepsilon + \varepsilon^{\alpha_{k-1}}\varepsilon^{\alpha}\varepsilon^{-2}\varepsilon \lesssim \varepsilon^{\alpha_{k-1}} + \varepsilon^{\alpha_k} \to 0.
\]
Finally, we deduce 
\[
  \langle u_k, \varphi \eta_\varepsilon \circ \rho \nabla\rho \rangle = \iint H_k \varphi \eta_\varepsilon \circ \rho \,\mathrm{d}x\mathrm{d}t + \langle DK_{k-1}, \varphi \eta_{\varepsilon}\circ \rho \rangle \underset{\varepsilon \to 0}{\longrightarrow} \iint_{(0,T)\times \partial\Omega} H_k\varphi \,\mathrm{d}S\mathrm{d}t, 
\]
where we have used the co-area formula and the spatial continuity of $H_k(u_0,\dots, u_{k-1})$.
\end{proof}

We are now ready to prove \eqref{eq.space-holder-reg}.
First, we extend the $u_j$, $j<k$ to some compactly-supported solutions $U_j \in L^{\infty}((0,T), C^{\alpha_j}(\mathbb{R}^2))$, in such a way that
\[
  \|U_j\|_{L^{\infty}_YC^{\alpha_j}(\mathbb{R}^2)} \lesssim \|u_j\|_{L^{\infty}_TC^{\alpha_j}(\overline{\Omega})}.
\]
Let $R>0$ such that these functions are all supported in $B(R)$.

Next, consider a solution $U_k$ to the following system 
\[
\begin{array}{rcl}
  \di(U_k) &=& F_k(U_0, \dots, U_{k-1}) \\ 
  \curl(U_k) &=& G_k(U_0, \dots, U_{k-1}).
\end{array}
\]
For instance define
\[
  U_k= \nabla \Delta^{-1} F_k + \nabla^{\perp} \Delta^{-1} G_k, 
\]

\begin{lemm}
There holds $U_k\in L^{\infty}((0,T),C^{\alpha_k}(\mathbb{R}^2))$. 
\end{lemm}

\begin{proof}
Expanding the expressions of $F_k$ and $G_k$ is suffices to estimate terms of the form
\[
  \nabla \Delta^{-1}J(U_i^{\ell},U_{j}^m), \qquad i+j=k-1,
\]
and similar terms with $\nabla^\perp$ in place of $\nabla$.

Observe that $\alpha_i+\alpha_j=(i+j+2)\alpha-(i+j) = 1+\alpha_k > 1$, therefore \cref{prop.derivative-exchange} yields 
\[  
  \|J(U_i^{\ell},U_j^m)\|_{L^{\infty}C_*^{\alpha_k-1}} = \|J(U_i^{\ell},U_j^m)\|_{L^{\infty}C_*^{\alpha_i+\alpha_j-2}} \lesssim \|u_i\|_{L^{\infty}_tC^{\alpha_i}}\|u_j\|_{L^{\infty}_tC^{\alpha_j}}.
\] 
Consequently, $F_k, G_k \in L^{\infty}((0,T),C_*^{\alpha_k-1}(\mathbb{R}^2))$. 

Finally, since $F_k$ and $G_k$ are supported on $B(R)$, by the preceding estimate on $\nabla \Delta^{-1}$ we obtain from \cref{lem.pseudo} that 
\[
  \|U_k\|_{L^{\infty}_tC^{\alpha_k}} \leq C(R)\left(\|F_k\|_{L^{\infty}_tC^{\alpha_k-1}} + \|G_k\|_{L^{\infty}_tC^{\alpha_k-1}} \right) < \infty. \qedhere 
\]
\end{proof}

As a consequence, it remains to study the remainder $R_k = u_k-U_k$ defined on $(0,T) \times \Omega$ and which satisfies:
\[
  \begin{array}{rcl}
  \di R_k & = & 0, \\ 
  \curl R_k & =& 0 \\ 
  R_k \cdot \nu & =& H_k - U_k\cdot \nu =: g_k,
  \end{array}
\]
where the boundary condition has to be understood in the collar boundary sense, once again. 
Note however that, we have $H_k\in L^\infty((0,T),C^{\alpha_{k-1}}(\partial\Omega))$, so that since $\alpha_{k-1}>\alpha_k$ in particular 
\[
  g_k \in L^{\infty}((0,T), C^{\alpha_k}(\partial\Omega)).
\]

\begin{lemm}\label{lem.remainder-pro}
Under the above assumptions, one has 
\[
  \|R_k\|_{L^{\infty}((0,T),C^{\alpha_k}(\overline{\Omega}))} \leq C(\Omega,\alpha_k)\|g_k\|_{L^{\infty}((0,T),C^{\alpha_k}(\partial\Omega))}.
\]
\end{lemm}

It follows from the lemma that $u_k = R_k +U_k \in L^{\infty}((0,T),C^{\alpha_k}(\overline{\Omega}))$.

We use the following elliptic estimate: 

\begin{lemm}\label{lem.elliptic}
Let $\Omega \subset \mathbb{R}^2$ be a smooth, bounded and simply connected domain.
Let $\beta \in (0,1)$, $g \in C^{\beta}(\partial\Omega)$, and $p \in (1,\infty)$. Let $H \in L^{p}(\Omega, \mathbb{R}^2)$ and assume that there holds 
\[
  \di H = 0, \qquad \curl H = 0, \qquad \text{in } \mathcal{D}'(\Omega),
\]
and $H \cdot \nu = g$, in the Green normal sense: 
\[
	\int_{\Omega} H \cdot \nabla \varphi \,\mathrm{d}x = \int_{\partial\Omega} g\varphi \,\mathrm{d}S, \qquad \text{for all } \varphi\in C^{\infty}(\overline\Omega).
\]
Then, $H=\mathcal{N}(g) \in C^{\beta}(\overline{\Omega})$, where $\mathcal{N}(g)=\nabla q$ with $q$ the unique mean-zero unique solution to the Neumann associated problem. Moreover 
\[
	\|\mathcal{N}(g)\|_{C^{\beta}(\overline\Omega)} \leq C(\Omega,\beta) \|g\|_{C^{\beta}(\partial\Omega)}.
\]
\end{lemm} 

\begin{proof}
Testing with $\varphi = 1$ we readily have $\int_{\partial\Omega} g \,\mathrm{d}S=0$, therefore we may consider $q=q[g]$, the unique mean-zero solution to the Neumann problem 
\[
  -\Delta q = 0 \quad\text{in } \Omega, \qquad \partial_\nu q = g \quad\text{on } \partial\Omega.
\]
Then, the Neumann--Shauder estimates give 
\[
	\|\nabla q\|_{C^\beta(\overline{\Omega})} \leq C(\Omega,\beta) \|g\|_{C^{\beta}(\partial\Omega)}.
\]
The vector field $h = H - \nabla q$ satisfies 
\[
  \di h = \curl h = 0, \qquad h \cdot \nu \vert_{\partial\Omega} = 0,
\]
where the latter identity is understood in the Green normal trace sense.

Then we use a weak Hodge decomposition argument. First, since $\Delta h =0$, Weyl's lemma yields $h \in C^{\infty}(\Omega)$. By Poincaré's lemma and because $\Omega$ is simply connected, there is a smooth function $P$ such that $h=\nabla P$, and since $\nabla P = h \in L^p(\Omega)$ we infer from the Poincaré inequality (In this context, a reference is \cite[Proposition 2.10]{AmroucheGirault1994}), we infer $P\in W^{1,p}(\Omega)$. We have therefore obtained that 
\[
  h \in L^p_\sigma(\Omega) = \{v \in L^p(\Omega,\mathbb{R}^2) : \di v = 0, \quad v\cdot\nu\vert_{\partial\Omega}=0\}, 
\]
with the boundary trace understood in the Green sense. 
Finally, by the Hodge decomposition 
\[
  L^p(\Omega,\mathbb{R}^2) = L^p_\sigma(\Omega) \oplus \nabla W^{1,p}(\Omega), 
\]
we therefore deduce that $h=0$, i.e. $H=\nabla q$, which finishes the proof.
\end{proof}

\begin{proof}[Proof of \cref{lem.remainder-pro}]
Given $\zeta \in C^{\infty}_c((0,T))$, define
\[
  R_\zeta = \langle R_k, \zeta\rangle_{t}, \qquad g_\zeta := \int_{(0,T)} \zeta(t)g_k(t) \,\mathrm{d}t, 
\]
where the first identity means 
\[
  \langle R_\zeta, \psi \rangle_{\mathcal{D}'(\Omega) \times \mathcal{D}(\Omega)} = \langle R_k, \zeta \otimes \psi\rangle_{\mathcal{D}'((0,T)\times \Omega) \times \mathcal{D}((0,T)\times \Omega)}, \qquad \psi \in C^{\infty}_c(\overline{\Omega},\mathbb{R}^2). 
\]
Note that $\di R_\zeta = \curl R_\zeta =0$ as distributions in $\Omega$. By Weyl's lemma, we have $R_\zeta\in C^{\infty}(\Omega)$. 

Since $R_k = \partial_t u_{k-1} + \di (u_{k-1}\otimes u) - U_k$, we have
\[
  R_\zeta = A_\zeta + \di B_\zeta,
\]
with 
\[
  A_\zeta = - \int_0^T \zeta'(t)u_{k-1}(t)\,\mathrm{d}t - \int_0^T \zeta(t)U_k(t) \,\mathrm{d}t, 
\]
\[
  B_\zeta = \int_0^T \zeta(t) (u_{k-1}(t)\otimes u(t)) \,\mathrm{d}t, 
\]
We have $A_\zeta \in L^{\infty}(\Omega)$ and $B_\zeta \in C^{\alpha_{k-1}}(\overline{\Omega})$. Fix $x \in \Omega$ and set $\delta=\frac{1}{2}\operatorname{dist}(x,\partial\Omega)$. Let $\eta_{\delta,x}$ be a radial mollified of integral one, and which is supported in $B(x,\delta)$. Using that $\int \nabla \eta_{\delta,x} =0$ and the mean-value property for the harmonic function $R_\zeta$, we have
\[
  R_\zeta(x) = \langle R_\zeta, \eta_{\delta,x}\rangle = \int_\Omega A_\zeta \eta_{\delta,x} \,\mathrm{d}y - \int_\Omega (B_\zeta(y)-B_\zeta(x)) \nabla_y \eta_{\delta,x}(y)\,\mathrm{d}y, 
\]
and therefore 
\[
  |R_\zeta(x)| \lesssim \|A_{\zeta}\|_{L^{\infty}} + \delta^{\alpha_{k-1}-1}[B_\zeta]_{C^{\alpha_{k-1}}} \leq C(\zeta) (1 + \operatorname{dist}(x,\partial\Omega)^{\alpha_{k-1}-1}). 
\]
By the co-area formula the last expression lies in $L^p(\Omega)$ as soon as $p(1-\alpha_{k-1})<1$, which gives in particular that $R_\zeta \in L^p(\Omega)$ for some $p>1$. By \cref{lem.weak-equiv} it follows that 
\[
  \int_{\Omega} R_\zeta \cdot \nabla \varphi \,\mathrm{d}x = \int_{\partial\Omega} g_\zeta \varphi \,\mathrm{d}S, \qquad \varphi\in C^{\infty}(\overline{\Omega}). 
\] 
Since 
\[
  R_\zeta = \mathcal{N}\left(\int_0^T \zeta(t)g_k(t)\,\mathrm{d}t\right) = \int_0^T \zeta(t) \mathcal{N}(g_k(t))\,\mathrm{d}t, 
\]
which holds for every $\zeta \in C^{\infty}_c(0,T)$ so that by density of tensor products in the space of test functions, it follows $R_k=\mathcal{N}(g_k)$ in $\mathcal{D}'((0,T)\times \Omega)$. The conclusion now comes from applying \cref{lem.elliptic} pointwise in time.
\end{proof}

\section{Proof of \cref{theo.Dk-regularity}: full time-space regularity}
\label{sec.time-reg}

We aim at proving $u_k = D^k u \in C^{\alpha_k}_{t,x}((0,T)\times \overline{\Omega})$ for all $k\geq 0$.

Our general method can be viewed as analog to \cite[Theorem 1.2]{isett22} although the implementation differs, and is partly inspired by that of \cite{ColomboDeRosa2020}

\medskip 
\noindent\textbf{Case $k=0$.} We know that $u \in L^{\infty}((0,T),C^{\alpha}(\overline{\Omega}))$, and recall that $p \in L^{\infty}((0,T),C^{2\alpha}_*(\overline{\Omega}))$, see \cite{DRLS24}. Therefore, 
\[
  \partial_t u = - \di (u\otimes u) - \nabla p \in L^{\infty}((0,T),C^{\alpha-1}_*(\Omega)).
\]
The conclusion that $u \in C^{\alpha}_{t,x}((0,T)\times \overline{\Omega})$ now follows from the interpolation inequality 
\[
  \|f\|_{L^{\infty}} \leq C(\Omega) \|f\|^{\alpha}_{C_*^{\alpha-1}(\Omega)}\|f\|_{C^{\alpha}(\overline{\Omega})}^{1-\alpha}, 
\]
applied to $f=u(t)-u(s)$, because 
\[
  \|u(t)-u(s)\|_{C_*^{\alpha-1}(\Omega)} \lesssim |t-s|, 
\]
and 
\[
  \|u(t)-u(s)\|_{C_*^{\alpha}(\overline\Omega)} \lesssim 1. 
\]
This above interpolation inequality is a consequence of the interpolation of Besov spaces on bounded domains, see \cite[Theorem 2.13]{Triebel2002}.

\medskip 
\noindent\textbf{Case $k\geq 1$.} Fix $k\geq 1$ and assume that $u_j \in C^{\alpha_j}([0,T] \times \overline{\Omega})$ holds for all $j < k$. We know that $u_{k} \in L^{\infty}((0,T),C^{\alpha_k}(\overline{\Omega}))$. The previous method does not work because estimating $\partial_t u_k$ would ask for estimation of $u_{k+1}$, which is not available, since we do not necessarily have $\alpha_{k+1}>0$.

One could instead attempt to recover the temporal Hölder regularity by considering the elliptic equations satisfied by $u(t+h)-u(t)$ in the spirit of \cite{ColomboDeRosa2020}. Indeed, by interpolation and the induction hypothesis, we have for $j<k$,
\[
  \|u_j(t+h)-u_j(t)\|_{C^{\alpha_j-\delta}} \lesssim h^\delta, \qquad 0<\delta< \alpha_j
\] 
and using the bilinearity of $J$, the differences
\[
  J(u_i^\ell(t+h),u_j^m(t+h)) - J(u_i^\ell(t),u_j^m(t)), 
\]
imply by \cref{lem.improved-reg}, a bound in $C_*^{\alpha_k-\delta-1}$ provided $\alpha_i-\delta + \alpha_j >1$, i.e. for $\delta < \alpha_k$, from which it follows by elliptic regularity 
\[
  \|u_k(t+h)-u_k(t)\|_{C^{\alpha_k-\delta}} \lesssim h^\delta, \qquad 0<\delta < \alpha_k, 
\]
which fails by an arbitrary small loss. 

We retain this analysis, but incorporate the fact that the material derivatives describe evolution along the flow rather than at fixed spatial points. We therefore compare the elliptic systems in moving coordinates by the flow associated to $u(t)$.

We make this strategy precise, and this will require the following approximation lemma.

\begin{lemm}\label{lem.approx1}
Let $\alpha \in (0,1)$, and let $v \in C^{\alpha}(\overline{\Omega},\mathbb{R}^2)$ be a divergence-free field, tangent to the boundary. Then, for all sufficiently small $h>0$ there exists a smooth divergence-free vector field $v_h$ tangent to the boundary, satisfying 
\[
  \|v-v_h\|_{L^{\infty}}\lesssim h^{\alpha} \|v\|_{C^{\alpha}(\overline{\Omega})}, \qquad \|\nabla^mv_h\|_{L^{\infty}} \lesssim h^{\alpha - m}\|v\|_{C^{\alpha}}, \quad m\in\{1,2\}.
\]
\end{lemm}

The proof of this lemma is postponed to \cref{sec.approx}

Fix some $t \in (0,T)$ and some sufficiently small $h>0$ such that $t+h<T$. Approximate $u(t)$ with a vector field $v_h$ by \cref{lem.approx1} and let $\Phi_\tau$ be the flow of $v_h$, which is incompressible and preserves $\overline{\Omega}$.

Then for $0\leq \tau \leq h$ we have the following estimates, which are derived from the fact that 
\[
  \partial_\tau \Phi_\tau = v_h(\tau,\Phi_\tau), \qquad \partial_\tau \nabla\Phi_\tau = \nabla \Phi_\tau \nabla v_h\circ \Phi_\tau, 
\]
and 
\[
  \partial_\tau \partial_{ij}^2 \Phi_\tau = (\partial_{ab}v_h^\ell \circ \Phi_\tau) \partial_i\Phi_\tau^a \partial_j \Phi_\tau^b  + (\partial_a v_h^\ell \circ \Phi_\tau)\partial^2_{ij}\Phi_\tau^a. 
\] 
We therefore have  
\[
  \|\Phi_\tau - \operatorname{id}\|_{L^{\infty}} \leq h, \qquad \|\nabla\Phi_\tau - I\|_{L^{\infty}} \leq h^\alpha, \qquad \|\nabla^2\Phi_\tau\|_{L^{\infty}} \leq h^{\alpha - 1}.
\]
Define 
\[
  U_j(\tau,x) = u_j(t+\tau,\Phi_\tau(x)), \qquad 0\leq j \leq k.
\]

Then, for $j<k$ we compute (in the sense of distributions): 
\[
  \partial_\tau U_j = U_{j+1} - \di (U_j \otimes q_\tau), \qquad q_\tau = (\nabla\Phi_\tau)^{-T}[(u(t+\tau)-v_h) \circ \Phi_\tau].
\]
Since $q_\tau$ is the pullback of the divergence free vector field $u(t+\tau)-v_h$, it follows that $q_\tau$ is itself divergence. Moreover, using the time regularity of $u$ and the approximation $v_h$, we obtain
\[
  \|q_\tau\|_{L^{\infty}_{x}} \lesssim \|u(t+\tau) - v_h\|_{L^{\infty}} \lesssim \|u(t+h)-u(t)\|_{L^{\infty}} + \|u(t)-v_h\|_{L^{\infty}} \lesssim \tau^\alpha + h^\alpha \lesssim h^\alpha.
\]

A central observation is the following lemma, whose proof is postponed to the end of this section.

\begin{lemm}\label{lem.improved-reg}
There exists $\lambda >1$ such that for all $j \in \{0, \dots, k-1\}$ and every $\delta \in (0,\alpha_j)$ one has  
\begin{equation}
  \label{eq.mean-value-interpolation}
  \|U_j(h)-U_j(0)\|_{C^{\alpha_j-\delta}(\overline{\Omega})} \lesssim h^{\lambda \delta}.
\end{equation}
\end{lemm}

\begin{rema}
The standard estimate would give $h^\delta \gg h^{\lambda \delta}$ on the right-hand side of \eqref{eq.mean-value-interpolation}. The gain is the small residual transport velocity $q_\tau$, we refer to the proof.
\end{rema}

Fix some $\beta <\min\left\{\alpha_k,\alpha-\alpha_k, \alpha_k\left(1-\frac{1}{\lambda}\right)\right\}$. Our goal is to estimate $V_k=U_k(h)-U_k(0)$ by looking at the elliptic equations it satisfies. 
Write $F_k[U(h)]$ for $F_k(U_0(h), \dots, U_{k-1}(h))$ and similarly for $G_k$ and $H_k$. 
Remark that there is some $\mathcal{F}_k \in C^{\beta}$ such that
\[
  F_k[U_k(h)] - F_k[U_k(0)] = \di \mathcal{F}_k, \qquad \|\mathcal{F}_k\|_{C^{\beta}} \lesssim h^{\alpha_k}. 
\]
Indeed, since $F_k$ is a sum of terms involving $J$, it suffices to consider terms of the form 
\[
  J(U_i(h)-U_i(0),U_j(h)), \qquad i+j=k-1,
\]
where we have omitted the component index for simplicity.

Recall that $\alpha_i+\alpha_j=1+\alpha_k$, and set $\delta = \alpha_k- \beta$, so that in particular
\[
  0< \delta < \alpha_i, \qquad (\alpha_i-\delta) + \alpha_j = 1+ \beta >1. 
\]
The regularity transfer from \cref{prop.derivative-exchange} and \cref{lem.improved-reg} yield  
\begin{align*}
   \|J(U_i(h)-U_i(0),U_j(h))\|_{C^{\beta-1}_*(\Omega)} & \lesssim \|U_i(h)-U_i(0)\|_{C^{\alpha_i-\delta}(\overline\Omega)}\|U_j(h)\|_{C^{\alpha_j}(\overline{\Omega})} \\ 
   &\lesssim h^{\lambda(\alpha_k-\beta)} \lesssim h^{\alpha_k}.  
\end{align*}
The claimed estimate on $\mathcal{F}_k$ follows by extending the fields $U_i(h)$ and $U_i(0)$, using a common linear extension operator, to compactly supported functions in $\mathbb{R}^2$ and applying $\nabla(-\Delta)^{-1}$, 
which is of order $-1$ on functions defined on a fixed ball.

Similarly, we obtain a vector field $\mathcal{G}_k \in C^\beta (\overline{\Omega},\mathbb{R}^2)$ such that   
\[
  G_k(U(h)) - G_k(U(0)) = \di \mathcal{G}_k, \qquad \|\mathcal{G}_k\|_{C^\beta(\overline{\Omega})} \lesssim h^{\alpha_k}.
\]

Let $\kappa = (\nabla\Phi_h)^{-T}$ and $U_k^{\perp}(h):=(U_k^2(h),-U_k^1(h))$. Since $\Phi_h$ is volume preserving, there holds 
\[
  \di (\kappa (w \circ \Phi_h)) = (\di w) \circ \Phi_h. 
\]
Moreover, using the divergence reformulation, we see that
\[
  J(f\circ \Phi_h, g\circ \Phi_h) = J(f,g) \circ \Phi_h, 
\]
so that 
\[
  \di(\kappa U_k(h)) = F_k[U(h)], \qquad \curl(\kappa U_k(h)) = \di(\kappa U_{k}^{\perp}) = G_k[U(h)].
\]
Subtracting the equation satisfied by $U_k(0)=u_k(t)$, we deduce that $V_k$ satisfies
\[
  \begin{array}{rcl}
  \di V_k & =& \di\left(\mathcal{F}_k - (\kappa - I)U_k(h)\right) \\ 
  \curl V_k & =& \di\left(\mathcal{G}_k-(\kappa-I)U_k^\perp(h)\right).
  \end{array}
\]
Since $\Phi_h$ preserves the boundary $\partial\Omega$, one has the identity 
\[
  U_k(h) \cdot (\nu \circ \Phi_h)=K_k[U(h)] \circ \Phi_h, \qquad \text{on } \partial\Omega, 
\]
where the composition on the right-hand side is understood as acting on the coefficients of $K_k$ only. It follows that
\[
  V_k \cdot \nu = H_k[U(h)] \circ \Phi_h - H_k(U(0)) + U_k(h)\cdot (\nu - \nu \circ \Phi_h), 
\]

Using the same arguments as in \cref{sec.space-reg}, we can write  
\begin{align*}
  \|V_k\|_{C^\beta} &\lesssim \|\mathcal{F}_k\|_{C^\beta} + \|\mathcal{G}_k\|_{C^\beta} + \|(\kappa -I)U_k(h)\|_{C^\beta} + \|(\kappa - I)U_k^\perp(h)\|_{C^{\beta}} \\ 
  &+ \|U_k(h) \cdot(\nu - \nu \circ \Phi_h)\|_{C^{\beta}(\partial\Omega)} + \|H_k[U(h)] \circ \Phi_h - H_k(U(0))\|_{C^\beta(\partial\Omega)}.
\end{align*}
Using the properties of $\Phi_h$, we have 
\[
  \|\kappa - I\|_{L^\infty} \lesssim h^\alpha, \qquad \|\nabla \kappa\|_{L^{\infty}} \lesssim h^{\alpha - 1}, 
\]
so that by interpolation we find $\|\kappa - I\|_{C^{\beta}}\lesssim h^{\alpha-\beta}$. It follows that 
\[
  \|(\kappa -I)U_k(h)\|_{C^\beta} + \|(\kappa - I)U_k^\perp(h)\|_{C^{\beta}} \lesssim h^{\alpha-\beta} \lesssim h^{\alpha_k}.
\]
Also, since $\nu$ is smooth and $\Phi_h$ is uniformly Lipschitz we find, again by interpolation: 
\[
  \|\nu - \nu \circ \Phi_h\|_{C^\beta(\partial\Omega)} \lesssim h^{1-\beta} \lesssim h^{\alpha_k}.
\]
Finally, using that $H_k$ is a polynomial with smooth coefficients we find 
\begin{align*}
  \|H_k[U(h)] \circ \Phi_h - H_k(U(0))\|_{C^\beta(\partial\Omega)}  & \lesssim h^{1-\beta} + \sum_{j=0}^{k-1} \|U_j(h)-U_j(0)\|_{C^{\beta}} \\ 
  &\lesssim h^{1-\beta} + \sum_{j=0}^{k-1} h^{\lambda(\alpha_k-\beta)} \lesssim h^{\alpha_k}.
\end{align*}
We have thus obtained $\|V_k\|_{C^{\beta}} \lesssim h^{\alpha_k}$, and in particular, it follows: 
\begin{align*}
  \|u_k(t+h) - u_k(t)\|_{L^{\infty}}  & \lesssim  \|V_k\|_{L^{\infty}}  + \|u_k(t+h) \circ \Phi_h - u_k(t+h)\|_{L^{\infty}} \\
  & \lesssim \|V_k\|_{L^{\infty}} + \|\Phi_h - \operatorname{id}\|_{L^{\infty}}^{\alpha_k} \lesssim h^{\alpha_k}.
\end{align*}

Combining this estimate with the spatial $C^{\alpha_k}$ regularity established in the previous section, yields the claimed space-time estimate.

\begin{proof}[Proof of \cref{lem.improved-reg}]
Since $\di q_\tau = 0$, for every fixed $x \in \overline{\Omega}$ we can write in the sense of distributions,  
\begin{align*}
  \partial_\tau U_j(\tau,y) &= U_{j+1}(\tau,y) - \di_y(U_j(\tau,y) \otimes q_\tau(y)) \\ 
  & = U_{j+1}(\tau,y) - \di_y((U_j(\tau,y)-U_j(\tau,x)) \otimes q_\tau(y)). 
\end{align*}
Integrating in times yields 
\[
  U_j(h)-U_j(0) = \int_0^h U_{j+1}(\tau,y)\,\mathrm{d}\tau - \di \int_0^h (U_j(\tau,y)-U_j(\tau,x))\otimes q_\tau(y) \,\mathrm{d}\tau =: A_h - \di_y B_{h,x}. 
\] 
Since $j<k$, the function $U_{j+1}$ is bounded. Using the spatial Hölder regularity of $U_j$ together with the bound $\|q_\tau\|_{L^{\infty}(\Omega)} \lesssim h^{\alpha}$ we find 
\[
  |A_h(y)| \lesssim h, \qquad |B_{h,x}(y)| \lesssim h^{1+\alpha}|x-y|^{\alpha_j}.
\]

In order to recover a pointwise estimate uniformly up to the boundary, we use a family of mollifier adapted to the boundary, which are inspired by \cite{ErnGuermond2016}. 

More precisely, for any $x\in \overline \Omega$, let $\eta_{\varepsilon,x} \in C^\infty_c(\Omega)$ be a noonnegative function of integral one satisfying 
\[
  \operatorname{supp} \eta_{\varepsilon,x} \subset B(x,C\varepsilon) \cap \Omega, \qquad \|\nabla \eta_{\varepsilon,x}\|_{L^1(\Omega)} \lesssim \varepsilon^{-1}.
\]
Let $F= U_j(h) -U_j(0)$. Then because $\|U_j(h)-U_j(0)\|_{C^{\alpha_j}(\overline{\Omega})} \lesssim 1$ we infer 
\[
  \left\vert F(x) - \int_\Omega F(y)\eta_{\varepsilon, x}(y)\,\mathrm{d}y\right\vert \lesssim \varepsilon^\alpha_j.
\]
Moreover, testing the identity for $F$ against $\eta_{\varepsilon,x}$ we find 
\[
  \left\vert\int_\Omega F \eta_{\varepsilon,x} \,\mathrm{d}y\right\vert \leq  \left\vert \int_\Omega A_h \eta_{\varepsilon,x}\,\mathrm{d}y \right\vert+ \left\vert \int_\Omega B_{h,x}\cdot \nabla \eta_{\varepsilon,x}\,\mathrm{d}y\right\vert \lesssim h + h^{1+\alpha}\varepsilon^{\alpha_j-1}.
\]
We have therefore obtained 
\[
  \|U_j(h)-U_j(0)\|_{L^\infty(\Omega)} \lesssim h + \varepsilon^{\alpha_j} + h^{1+\alpha}\varepsilon^{\alpha_j-1}, 
\]
so that taking $\varepsilon = h^{1+\alpha}$ yields to 
\[
  \|U_j(h)-U_j(0)\|_{L^{\infty}(\Omega)} \lesssim h + h^{(1+\alpha)\alpha_j} \lesssim h^{\lambda\alpha_j}, 
\]
where $\lambda = \min\{1+\alpha, \alpha^{-1}\} >1$. 

Interpolation with the uniform $C^{\alpha_j}$ bounds give for all $\delta \in (0,\alpha_j)$, 
\[
  \|U_j(h)-U_j(0)\|_{C^{\alpha_j-\delta}(\overline{\Omega})} \lesssim \|U_j(h) -U_j(0)\|_{L^{\infty}(\Omega)}^{\frac{\delta}{\alpha_j}} \|U_j(h) - U_j(0)\|_{C^{\alpha_j}(\overline{\Omega})}^{1-\frac{\delta}{\alpha_j}} \lesssim h^{\lambda \delta}. \qedhere 
\] 
\end{proof}

\section{Proof of \cref{theo.smoothness}}
\label{sec.traj}

Consider a particle trajectory, i.e. a solution $t \mapsto X_t(x)$,  to the differential equation:
\[
  \begin{array}{rcl}
  \partial_t X_t(x) & = & u(t,X_t(x)), \\ 
  X_0(x) & = & x.
  \end{array}
\]
Note that the solutions to this differential equation need not be unique: this constitutes one of the difficulties in the analysis. See for instance \cite{isett22,isett25} for the same issue in the case of the torus. 

Our main goal is to establish the identities  
\begin{equation}
  \label{eq.derivative-k}
  \frac{\mathrm{d}^{k+1}}{\mathrm{d}t^{k+1}}X_t(x) = D^k u(t,X_t(x)), 
\end{equation}
from which the regularity of the trajectories follows from that of $D^k u$, obtained in \cref{theo.Dk-regularity}.

A direct approximation using mollified velocity fields $u_\varepsilon$ would require the control of remainders arising from the comparison between $D^k_\varepsilon u_\varepsilon$ and $(D^ku)_\varepsilon$. Instead, we propose a strategy that estimate each material derivative at a time, using an approximation suited to bounded domains with boundaries.

Our key differentiation lemma is the following.

\begin{lemm}\label{lem.approx}
Let $\alpha, \beta \in (0,1)$ be such that $\alpha + \beta > 1$ and let $u, f, g \in C^0([0,T]\times \overline{\Omega})$ with $u\in L^{\infty}((0,T), C^\alpha(\overline{\Omega}))$, $f\in L^{\infty}((0,T), C^\beta(\overline{\Omega}))$ and 
\[
  Df = g, \qquad \text{ in } \mathcal{D}'((0,T)\times \Omega).
\] 
Assume also that $\di u = 0$, and $u\cdot \nu\vert_{\partial\Omega} = 0$. Then, for any trajectory $X_\tau(x)$ with values in $\overline{\Omega}$, there holds 
\[
  f(t,X_t(x)) - f(s,X_s(x)) = \int_s^t g(\tau, X_\tau(x))\,\mathrm{d}\tau, \qquad 0<s<t<T.
\]
\end{lemm}
One can then apply this lemma to $f=u_k$ and $g=u_{k+1}$. Choosing $\alpha > \frac{k+1}{k+2}$ ensures $\alpha_{k+1}>0$ and also $\alpha + (\alpha_k-1) = \alpha_{k+1} >0$, so that the assumptions of the lemma are met and therefore
\[
  u_k(t,X_t(x)) - u_k(s,X_s(x)) = \int_s^t u_{k+1}(\tau,X_\tau(x))\,\mathrm{d} \tau.
\]
Using (\cref{theo.Dk-regularity}) that $u_{k+1} \in C^{\alpha_{k+1}}([0,T]\times \overline{\Omega}) \subset C^0([0,T]\times \overline{\Omega})$, we infer \eqref{eq.derivative-k} by induction. 

Composing with the Lipschitz function $t\mapsto X_t(x)$ yields that $t\mapsto X_{t}(x)$ is $C^{k+1,\alpha_k}([0,T])$, and this yields for all $k\geq 0$, therefore proving \cref{theo.smoothness}.

\begin{proof}[Proof of \cref{lem.approx}]
By smoothness of $\Omega$, one can consider a finite cover of $\overline{\Omega}$ by open sets $\{\mathcal{U}_m\}_{1 \leq m \leq M}$ such that there is a constant $c>0$ satisfying the following. 
For each $m \in \{1, \dots, M\}$ there exists some vector $e_m\in\mathbb{R}^2$ and some $\varepsilon_m>0$ such that 
\[
  B(x+\varepsilon e_m,c\varepsilon) \subset \Omega, \qquad x\in \mathcal{U}_m \cap \overline{\Omega}, \quad 0<\varepsilon < \varepsilon_m.
\] 
For the sets $\mathcal{U}_m$ included in the interior of $\Omega$, one can simply fix $e_m=0$, and if $\mathcal{U}_m \cap \partial\Omega \neq \varnothing$, one can take $e_m$ pointing in the interior of $\Omega$, which we can do up to considering small enough $\mathcal{U}_m$.

Fix some $m\in \{1, \dots, M\}$ and consider a nonnegative function $\eta \in C^{\infty}_c(B(0,c))$ with integral one, and define the approximation, valid for $x \in \mathcal{U}_m \cap \overline{\Omega}$, 
\[
  S_\varepsilon f(t,x) = \int_\Omega K_{\varepsilon,x}(y) f(t,x)\,\mathrm{d}y, \qquad K_{\varepsilon,x}(y)=\varepsilon^{-2}\eta\left(\frac{x+\varepsilon e_m -y}{\varepsilon}\right).
\] 
Note that the kernel $K_{\varepsilon, x}$ is nonnegative, has integral one and is compactly supported in $\Omega$. Moreover, the following holds:
\[
  \nabla_x K_{\varepsilon,x}(y) = - \nabla_y K_{\varepsilon,x}(y), \qquad \|\nabla_x K_{\varepsilon,x}\|_{L^1_y} \lesssim \varepsilon^{-1}.
\]
Note also that if $y\in \operatorname{supp} K_{\varepsilon,x}$ then this forces $|x-y|\lesssim \varepsilon$. Using these observations, it follows that
\[
  |S_\varepsilon f(t,x) - f(t,x)| \leq \int_{\Omega} K_{\varepsilon,x}(y)|f(t,x)-f(t,y)|\,\mathrm{d}y \lesssim \varepsilon^\beta \|f\|_{L^{\infty}_tC^\beta_x}, 
\]
so that we have proven:
\[
  \|S_\varepsilon f - f\|_{L^{\infty}((0,T)\times (\mathcal{U}_m\cap \overline{\Omega}))} \lesssim \varepsilon^\beta \underset{\varepsilon\to 0}{\longrightarrow} 0, 
\]
which is the error bound we will need. 

We are now ready to start the proof of the lemma. Write the equation satisfied by $f$ in divergence form:
\[
  \partial_t f + \di(fu)=g, \qquad \text{in } \mathcal{D}'((0,T)\times\Omega), 
\]
that is for every $\varphi \in C^{\infty}_c((0,T)\times \Omega)$, 
\[
  - \iint f \partial_t\varphi \,\mathrm{d}y\mathrm{d}t - \iint fu\cdot \nabla_y \varphi \,\mathrm{d}y\mathrm{d}t = \iint g\varphi \,\mathrm{d}y\mathrm{d}t.
\]
For a fixed $x \in \mathcal{U}_m \cap \overline{\Omega}$, test the equation with
\[
  \varphi(t,y) = \zeta(t)K_{\varepsilon,x}(y), \qquad \zeta \in C^{\infty}_c((0,T)).
\]
We obtain 
\[
  - \int_0^T \zeta'(t)S_\varepsilon f(t,x) = \int_0^T \zeta(t)\left(S_\varepsilon g(t,x) + \int_\Omega f(t,y)u(t,y)\cdot \nabla_y K_{\varepsilon,x}\,\mathrm{d}y\right)\,\mathrm{d}t, 
\]
and since $\zeta$ is arbitrary, we find 
\[
  \partial_tS_\varepsilon f(t,x) = S_\varepsilon g(t,x) + \int_\Omega f(t,y)u(t,y)\cdot \nabla_yK_{\varepsilon,x}(y) \,\mathrm{d}y, 
\]
which holds in the classical sense since the right-hand side is continuous by assumption. 
We also have 
\[
  u(t,x) \cdot \nabla_x S_\varepsilon f(t,x) = \int_\Omega f(t,y)u(t,x) \cdot \nabla_x K_{\varepsilon,x}(y) \,\mathrm{d}y. 
\]
Adding these two identities and using that $\nabla_x K_{\varepsilon,x} = - \nabla_y K_{\varepsilon,x}$ we obtain 
\begin{align*}
  DS_\varepsilon f(t,x) & = S_\varepsilon g(t,x) + \int_\Omega f(t,y)  (u(t,x)-u(t,y))\cdot \nabla_x K_{\varepsilon,x}(y)\,\mathrm{d}y \\ 
  & =: S_\varepsilon g(t,x) + R_{\varepsilon}(t,x).
\end{align*}
Next, because $u$ is divergence-free and $K_{\varepsilon,x}$ is compactly supported in $\Omega$, we have (using anti-symmetry of derivatives for $K$ again):
\begin{align*}
   \int_\Omega  (u(t,x)-u(t,y))\cdot\nabla_x K_{\varepsilon,x}(y) \,\mathrm{d}y & = u(t,x) \cdot \nabla_x \int_{\Omega} K_{\varepsilon,x}(y)\,\mathrm{d}y + \int_\Omega u(t,y)\cdot \nabla_y K_{\varepsilon,x}(y) \,\mathrm{d}y \\ 
   & = 0. 
\end{align*}
Therefore, we can rewrite the remainder term as
\[
  R_\varepsilon(t,x) = \int_\Omega \nabla_x K_{\varepsilon,x}(y) \cdot (u(t,x) - u(t,y))(f(t,y)-f(t,x))\,\mathrm{d}y.
\]
Using the bounds on $\nabla_x K_{\varepsilon,x}$ and the Hölder regularities of $u$ and $f$ we can bound:
\begin{equation*}
  |R_\varepsilon(t,x)| \lesssim \varepsilon^{\alpha + \beta} \|\nabla_x K_{\varepsilon,x}\|_{L^1_y(\Omega)}\|u\|_{L^{\infty}_xC^\alpha_x} \|f|_{L^{\infty}_xC^\beta_x} \lesssim \varepsilon^{\alpha + \beta -1}\|u\|_{L^{\infty}_xC^\alpha_x} \|f|_{L^{\infty}_xC^\beta_x}.
\end{equation*}
Since $\alpha + \beta >1$, it follows that 
\begin{equation}
    \label{eq.R-eps-est}
    \|R_\varepsilon\|_{L^{\infty}((0,T)\times (\mathcal{U}_m \cap \overline{\Omega}))}\lesssim \varepsilon^{\alpha + \beta -1} \underset{\varepsilon\to 0}{\longrightarrow}0. 
\end{equation}

Let $0<s<t<T$ and assume for simplicity that the trajectory $X_\tau(x)$ stays in the open set $\mathcal{U}_m$ on this time interval $[s,t]$. There is no loss in generality, since by continuity of the trajectories and compactness of $[s,t]$, we can find a finite subdivision of $[s,t]$ such that the trajectory stays in a single $\mathcal{U}_m$ on each interval.

Because $S_\varepsilon f$ is continuously differentiable in time and space, one can write: 
\[
  \frac{\mathrm{d}}{\mathrm{d}\tau} S_\varepsilon f(\tau, X_\tau(x)) = DS_\varepsilon f(\tau,X_\tau(x)) = S_\varepsilon g(\tau,X_\tau(x)) + R_\varepsilon(\tau,X_\tau(x)). 
\]
Integrating on $[s,t]$ and using \eqref{eq.R-eps-est} provides us with 
\[
  S_\varepsilon f(t,X_t(x)) - S_\varepsilon f(s,X_s(x)) = \int_s^t S_\varepsilon g(\tau,X_\tau(x))\,\mathrm{d}\tau + \varepsilon^{\alpha+\beta -1} \mathcal{O}(|t-s|). 
\]
By uniform continuity of $f$ and $g$ on $[s,t]\times \overline{\Omega}$ we have 
\[
  \|S_\varepsilon f - f\|_{L^{\infty}((s,t)\times \mathcal{U}_m\cap \overline{\Omega})} +  \|S_\varepsilon g - g\|_{L^{\infty}((s,t)\times \mathcal{U}_m\cap \overline{\Omega})} \underset{\varepsilon\to 0}{\longrightarrow} 0.
\]
Passing to the limit therefore yields the lemma.
\end{proof}

\section{Proof of \cref{thm.pressure-reg}}
\label{sec.pressure}

We already know \cite{DRLS24} that for every $\alpha \in (0,1)$, there holds $p \in L^{\infty}((0,T),C_*^{2\alpha}(\overline{\Omega}))$. Our main goal is to prove the corresponding Hölder regularity in time. To this end, fix a standard mollifier $\eta$ supported in $B(0,1)$ which we take \textit{even}, and $\eta_h=h^{-2}\eta(h^{-1}\cdot)$. Define the spatial regularization $p_h=\eta_h *_x p$, which is well-defined for $(t,x) \in (0,T)\times \Omega_h$ where 
\[
  \Omega_h=\{y \in \Omega : \operatorname{dist}(y,\partial\Omega) >h\}.
\]
We will establish the following: 

\begin{prop}\label{prop.pressure-prop}
There exists $C>0$ such that for every sufficiently small $h>0$: 
\begin{equation}
  \label{eq.zygmund-holder-est}
  |p_h(t+h,x)-2p_h(t,x)+p_h(t-h,x)| \leq C h^{2\alpha}, \qquad (t,x) \in (h,T-h) \times \Omega_h. 
\end{equation}
\end{prop}

Before proceeding to the proof of \cref{thm.pressure-reg}, let us justify that the pressure is at least continuous in space-time, so that pointwise evaluations below will be justified. Since $p \in L^{\infty}((0,T),C^{2\alpha}_*(\overline{\Omega}))$, let $t \in [0,T]$ and consider $t_n \to t$, with $t_n$ belonging to the full-measure set of times for which the pressure equation is satisfied (in its weak formulation). Since $p \in L^{\infty}((0,T),C^{2\alpha}_*(\overline{\Omega}))$, the sequence $\{p(t_n)\}_{n\geq 1}$ is relatively compact in $C^0(\overline{\Omega})$. Moreover, since we know $u \in C^{\alpha}([0,T]\times \overline{\Omega})$, any limit points $p_*$ satisfies 
\[
  - \int_\Omega p_*\Delta \varphi \,\mathrm{d}x = \int_\Omega (u(t)\otimes u(t)):D^2\varphi \,\mathrm{d}x, \qquad \varphi \in C^2(\overline{\Omega}), \quad \partial_\nu \varphi\vert_{\partial\Omega} = 0.
\]
By uniqueness of the pressure (normalized with zero spatial average), all limits points coincide, independently of the approximation sequence. Therefore, this defines a continuous representation for the pressure $p$.

\begin{proof}[Proof of \cref{thm.pressure-reg}]
By spatial regularity of the pressure and symmetry of the mollifier $\eta$ one can force the second-order difference for $p_h$:
\begin{align*}
  |p_h(t,x)-p(t,x)| &= \frac{1}{2} \left\vert \int_{\mathbb{R}^2} \eta_h(y)(p(t,x+y)+p(t,x-y)-2p(t,x))\,\mathrm{d}y \right\vert \\ 
  & \lesssim \|p(t)\|_{C_*^{2\alpha}(\overline{\Omega})} \int_{\mathbb{R}^2} \eta_h(y)|y|^{2\alpha}\,\mathrm{d}y \\ 
  & \lesssim h^{2\alpha}, 
\end{align*}
where the constant is uniform in $(t,x) \in (0,T)\times\Omega_h$. Applying \cref{prop.pressure-prop}, it follows that
\begin{multline*}
  |p(t+h,x)-2p(t,x)+p(t-h,x)| \leq |p_h(t+h,x)-2p_h(t,x)+p_h(t-h,x)| \\ + |p(t+h,x)-p_h(t+h,x)|
  + 2|p(t,x)-p_h(t,x)| + |p(t-h,x)-p_h(t-h,x)| \lesssim h^{2\alpha}.
\end{multline*}
For convenience, writing $q_h(t) = p(t+h,\cdot)-2p(t,\cdot)+p(t-h,\cdot)$, we have obtained: 
\[
   |q_h(t,x)| \lesssim h^{2\alpha}, \qquad (t,x) \in (h,T-h) \times \Omega_h. 
\]
By the triangle inequality and the spatial regularity one also has 
\[
  \|q_h(t)\|_{C^{2\alpha}_*(\overline{\Omega})} \lesssim \|p\|_{L^{\infty}C^{2\alpha}_*(\overline{\Omega})} \lesssim 1. 
\]

Next, we extend the estimates up to the boundary. In order to do so, use the smoothness of $\partial\Omega$, which provides $\delta >0$ such that every point $x$ in the boundary collar $\overline{\Omega}\setminus \Omega_\delta$ can be written uniquely as
\[
  x = x_\tau - s\nu(x_\tau), \qquad x_\tau \in \partial\Omega, \quad s = \operatorname{dist}(x,\partial\Omega),
\]
where $\nu$ denotes the outward unit normal to $\partial\Omega$. The choice of $\delta$ also ensures
\[
  \operatorname{dist}(x_\tau - r \nu (x_\tau),\partial\Omega)=r \qquad 0\leq r < \delta.
\] 

Let $x \in \overline{\Omega} \setminus \Omega_h$, so that the corresponding $s$ belongs to $[0,h]$. Consider the points 
\[
  x_1=x - 2h\nu(x_\tau), \qquad x_2 = x - 4h\nu(x_\tau).
\]
It turns that for $h < \frac{\delta}{5}$ one has
\[
  \operatorname{dist}(x_j, \partial\Omega)= s+2jh >h, \qquad j\in\{1,2\}, 
\]
and therefore one has $x_1, x_2 \in \Omega_h$, and the points $x, x_1, x_2$ are equally spaced along the normal direction, with $x_1$ being the mid-point of $x$ and $x_2$. 

The spatial $C_*^{2\alpha}$ regularity of $q_h(t)$ then implies:  
\[
  |q_h(t,x) - 2q_h(t,x_1) + q_h(t,x_2)| \lesssim |2h\nu(x_\tau)|^{2\alpha} \|q_h(t)\|_{C_*^{2\alpha}(\overline{\Omega})} \lesssim h^{2\alpha}.
\]
Since $x_1, x_2 \in \Omega_h$, one can use the already proven estimates: 
\[
  |q_h(t,x_1)| + |q_h(t,x_2)| \lesssim h^{2\alpha}, 
\]
and thus  
\[
  |q_h(t,x)| \leq |q_h(t,x) - 2q_h(t,x_1) + q_h(t,x_2)| + 2|q_h(t,x_1)| + 2 |q_h(t,x_2)| \lesssim h^{2\alpha}.
\]
Therefore: 
\[
  \|p(t+h,x)-2p(t,x)+p(t-h,x)\|_{L^{\infty}(\overline{\Omega})} \lesssim h^{2\alpha}, 
\]
which means $p \in C^{2\alpha}_*([0,T],L^{\infty}(\Omega))$. Combining with $p\in L^{\infty}((0,T),C^{2\alpha}_*(\overline{\Omega}))$ one obtains the claimed regularity.
\end{proof}

\subsection{Proof of \cref{prop.pressure-prop}}

The idea is to compare $p$ with its spatial regularization at scale $h$, which we write $p_h$. We will also need mollification of the Euler equations at a smaller spatial scale 
\[
  \ell \sim h^{\delta} < h, \qquad \delta = 1+ \frac{\alpha}{2}>1
\]
The introduction of these two different regularization scales allows absorbing the accumulation of regularization error which arrives from the different spatial scales contributing to the pressure. This is efficiently observed with the Green kernel representation of the pressure.

Write $u_\ell=\eta_\ell *_xu$, $p_\ell = \eta_\ell *_x p$, so that
\[
  \partial_t u_\ell + u_\ell \cdot \nabla u_\ell = -\nabla p_\ell - \di R_\ell, \qquad R_\ell = (u\otimes u)_\ell - u_\ell \otimes u_\ell.
\]
Note that we have the mollification identities and estimates: 
\[
  \di u_\ell = 0, \qquad \|R_\ell\|_{L^{\infty}((0,T)\times \Omega_\ell)} \lesssim \ell^{2\alpha}, \qquad \|\nabla u_\ell\|_{L^{\infty}((0,T)\times \Omega_\ell)} \lesssim \ell^{\alpha-1}, 
\]
At scale $h$, recall that the Hölder--Zygmund regularity of the pressure gives 
\[
  |p_h(\tau,x)-p(\tau,x)| \lesssim h^{2\alpha}, \qquad x \in \Omega_h. 
\]

Next, we obtain a kernel representation formula for $p_h$. To this end, we need to mollify the Green function. Fix a small enough $h>0$, and $(t,x) \in (h,T-h) \times\Omega_h$.

Let $\phi_{x,h}$ the unique zero-average solution to the Neumann problem
\[
  \begin{array}{rcll}
  - \Delta \phi_{h,x} &=& \eta_h(x- \cdot) - \frac{1}{|\Omega|} & \text{in } \Omega \\ 
  \partial_\nu \phi_{h,x} &=& 0 & \text{on } \partial\Omega. 
  \end{array}
\]
Recall that the pressure $p$ satisfies the weak formulation
\[
  -\int_\Omega p \Delta \phi \,\mathrm{d}y = \int_\Omega (u\otimes u):D^2\phi \,\mathrm{d}y, \qquad \phi \in C^{\infty}(\overline{\Omega}), \quad \partial_\nu \phi\vert_{\partial\Omega} = 0.
\]
Test the above formulation with $\phi = \phi_{h,x}$, so that with the notation $K_{ij}=\partial_{ij}^2\phi_{h,x}$ one has 
\[
  p_h(\tau,x)= \int_\Omega K_{ij}(y) u^i(\tau,y)u^j(\tau,y)\,\mathrm{d}y,
\]
and remark that by incompressibility of $u$ and tangency of $u$ at the boundary\footnote{We use $\int_\Omega K_{ij}(y) u^i(\tau,y)\,\mathrm{d}y = \int_\Omega u(\tau,y) \cdot \nabla \partial_j \phi_{h,x}(y)\,\mathrm{d}y=0$.}, we can write 
\begin{equation}
  \label{eq.ph-eq}
  p_h(\tau,x) = \int_\Omega K_{ij}(y)w^i(\tau,y)w^j(\tau,y)\,\mathrm{d}\tau - u^i(t,x)u^j(t,x) \int_\Omega K_{ij}(y)\,\mathrm{d}y,
\end{equation}
with $w(\tau,y) = u(\tau,y)-u(t,x)$. 
This constitutes the starting point of our analysis. 

The kernel $K$ satisfies  
\begin{equation}
  \label{eq.kernel-decay-bounds}
  |K(y)| \lesssim (h+|x-y|)^{-2} , \qquad |\nabla K(y)| \lesssim (h+|x-y|)^{-3}.  
\end{equation}
These estimates follow from the pointwise bounds on the Neumann Green function $G$ established for instance in \cite[Theorem C.1]{DeRosaLatoccaStefani2023}, together with interior and boundary Schauder estimates, indeed writing 
\[
  \nabla \phi_{h,x}(y) = \int_\Omega \nabla_y G(z,y) \eta_h(x-z)\,\mathrm{d}z, 
\]
one has
\[
  |\nabla \phi_{h,x}(y)| \lesssim \int_\Omega \frac{\eta_h(x-z)}{|z-y|}\,\mathrm{d}z \lesssim (h+|x-y|)^{-1}, 
\]
then (localized) Schauder estimates imply \eqref{eq.kernel-decay-bounds}.

Now, we introduce a dyadic decomposition of the kernel 
\[
  K = \sum_{r \geq h} K^r, \qquad r \in 2^{\mathbb{N}}h,
\]
where for $r>h$ the kernel $K^r$ is supported in an annulus centered at $x$, of inner and outer radius comparable to $r$, while $K^h$ is supported on a ball centered at $X$ and of radius comparable to $h$. In particular, by \eqref{eq.kernel-decay-bounds} there holds
\[
  |K^r(y)| \lesssim r^{-2}, \qquad |\nabla K^r(y)| \lesssim r^{-3},
\]
and therefore 
\[
  \|K^r\|_{L^1(\Omega)} \lesssim 1, \qquad \|\nabla K^r\|_{L^1(\Omega)} \lesssim r^{-1}. 
\]
Note that since $\Omega$ is bounded, only finitely many dyadic scales $r$ contribute to this decomposition, their number has order $1+|\log h|$.

One can therefore rewrite
\begin{equation}
  \label{eq.ph-eq-2}
  p_h(\tau,x) = \sum_{r\geq h} \int_\Omega K_{ij}^r(y)w^i(\tau,y)w^j(\tau,y)\,\mathrm{d}\tau + c(h,t,x),
\end{equation}
where $c(h,t,x) = -u^i(t,x)u^j(t,x) \int_\Omega K_{ij}(y)\,\mathrm{d}y$ is independent of $\tau$.

For the reader's convenience, we use the following time discrete difference notation. For order one: $\delta_h f(\tau) = f(\tau +h)-f(\tau)$ and for order two $\delta_h^2f(\tau)=f(\tau + h) - 2f(\tau) + f(\tau-h)$. 

The space-time regularity of $u$ yields 
\[
  |w(\tau,y)| \lesssim |\tau - t|^{\alpha} + |x-y|^{\alpha} \lesssim r^{\alpha}
\]
and 
\[
  |\delta_hw(\tau,y)| \lesssim h^{\alpha}
\]
for any $[t-h,t+h] \times \operatorname{supp} K_r$. 

Let $\chi_\ell \in C_c^{\infty}(\Omega)$ be a cutoff vanishing in $\Omega \setminus \Omega_{2\ell}$ and equal to one in $\Omega_{3\ell}$, and also enjoying the bounds 
\[
  0 \leq \chi_\ell \leq 1, \qquad |\nabla \chi_\ell| \lesssim \ell^{-1}. 
\]
The regularized pressure we consider is the following: 
\[
  P(\tau)=\int_\Omega \chi_\ell(y)K_{ij}(y)w^{i}_{\ell}(\tau,y)w^j_\ell(\tau,y)\,\mathrm{d}y, \qquad w_\ell = u_\ell - u(t,x).
\]
 
We first show that $P$ is a suitable approximation of $p_h$. 
By smoothness of $\partial\Omega$ and since $\ell \leq r$, we can estimate 
\[
  |\{y \in \Omega : \operatorname{dist}(y,\partial\Omega) \lesssim \ell , |x-y| \lesssim r\}| \lesssim \ell r, 
\] 
so that combining with the estimates on $K^r$ it follows that 
\[
  \|(1-\chi_\ell)K^r\|_{L^1(\Omega)} \lesssim \frac{\ell}{r}, \qquad \|\chi_\ell K^r\|_{L^1(\Omega)} \lesssim 1, 
\]
and also 
\[
  \|\nabla(\chi_\ell K^r)\|_{L^1(\Omega)} \lesssim  \|\chi_\ell \nabla K^r\|_{L^1(\Omega)}  + \|K^r\nabla \chi_\ell\|_{L^1(\Omega)}  \lesssim r^{-1} + r^{-2}\ell^{-1}(\ell r) \lesssim r^{-1}. 
\]
Extending $\chi_\ell K^r$ by zero outside $\Omega$, mollification estimates in $W^{1,1}(\mathbb{R}^2)$ provide us with
\begin{align*}
  \|\eta_\ell * (\chi_\ell K^r) - K^r\|_{L^1(\Omega)} & \leq \|\eta_\ell * (\chi_\ell K^r) - \chi_\ell K^r\|_{L^1(\mathbb{R}^2)} + \|(1-\chi_\ell)K^r\|_{L^1(\Omega)} \\
  &\lesssim \ell \|\nabla(\chi_\ell K^r)\|_{L^1(\mathbb{R}^2)} + \frac{\ell}{r} \lesssim \frac{\ell}{r}.  
\end{align*}
The bounds on $w$ and $\delta_hw$ imply 
\[
  |\delta_h^2(w^iw^j)(t,y)| \lesssim h^\alpha r^\alpha, \qquad y \in \left(\operatorname{supp}(K^r) + B(0,C\ell)\right)\cap \Omega.
\]
Using the symmetry of the mollifier $\eta$ we may write:
\[
  P(\tau)=\sum_{r \geq h} \int_\Omega \chi_\ell K_{ij}^r(w^i_\ell w^j_\ell - (w^iw^j)_\ell) \,\mathrm{d}y + \sum_{r \geq h} \int_\Omega (\eta_\ell * (\chi_\ell K^r))w^iw^j \,\mathrm{d}y.
\]
Therefore, 
\begin{align*}
  P(\tau)- p_h(\tau,x) + c(h,t,x) &= \sum_{r \geq h} \int_\Omega \chi_\ell K_{ij}^r(w^i_\ell w^j_\ell - (w^iw^j)_\ell) \,\mathrm{d}y \\ 
  &  + \sum_{r \geq h} \int_\Omega (\eta_\ell * (\chi_\ell K^r)-K_{ij}^r)w^iw^j \,\mathrm{d}y.
\end{align*}
Combining the above estimates and the commutator estimate 
\[
  \|(w^iw^j)_{\ell} - w^i_\ell w^j_\ell\|_{L^{\infty}(\Omega_\ell)} \lesssim \ell^{2\alpha}, 
\]
we arrive at 
\begin{align*}
  |\delta_h^2p_h(t,x) - \delta_h^2P(t)| &\lesssim \sum_{r \geq h} \left(\ell^{2\alpha} + \frac{\ell}{r} h^\alpha r^{\alpha}\right) \\ 
  & \lesssim \ell^{2\alpha} (1+|\log h|) + \ell h^{2\alpha - 1} \lesssim h^{2\alpha},
\end{align*}
where we recall that $\ell \sim h^{1+\frac{\alpha}{2}}$.

The proof of \cref{prop.pressure-prop} is therefore reduced to proving 
\begin{equation}
  \label{eq.Q-est}
  |\delta_h^2P(t)| \lesssim h^{2\alpha}. 
\end{equation}
In order to do so, observe that $w_\ell$ solves 
\[
  \partial_t w_\ell + u_\ell \cdot \nabla w_\ell = - \nabla p_\ell - \di R_\ell. 
\]
We use the formula:
\[
  \delta_h^2P(t) = \int_{t-h}^t (P'(\tau + h) - P'(\tau))\,\mathrm{d}\tau. 
\]
Our next task is to differentiate $P$ with respect to $\tau$. We have
\begin{multline*}
  P'(\tau) = - 2 \int_\Omega \chi_\ell K_{ij}w^i_\ell u^m_\ell \partial_mw^j_\ell \,\mathrm{d}y  - 2 \int_\Omega \chi_\ell K_{ij}w^i_\ell \partial_j p_\ell \,\mathrm{d}y
 - 2 \int_\Omega \chi_\ell K_{ij}w^i_\ell \partial_m R^{jm}_\ell\,\mathrm{d}y.
\end{multline*}
By symmetry of $K$ we can write 
\[
  2 \int_\Omega \chi_\ell K_{ij}w^i_\ell u^m_\ell \partial_mw^j_\ell \,\mathrm{d}y = \int_\Omega \chi_\ell K_{ij}u^m_\ell \partial_m(w^i_\ell w^j_\ell) \,\mathrm{d}y.
\]
Integrating by parts, using the incompressibility of $u_\ell$ and the compact support of $\chi_\ell$ in $\Omega_\ell$ yields the decomposition:
\[
  P'(\tau)  = T_1(\tau) -2 T_2(\tau) - 2T_3(\tau), 
\]
with 
\[
  T_1 = \int_\Omega \chi_\ell \partial_m K_{ij}u^m_\ell w^i_\ell w^j_\ell \,\mathrm{d}y + \int_\Omega (u_\ell \cdot \nabla \chi_\ell)K_{ij} w^i_\ell w^j_\ell \,\mathrm{d}y, 
\]
\[
    T_2 = \int_\Omega \chi_\ell K_{ij}w^i_\ell \partial_m R^{jm}_\ell \,\mathrm{d}y. \qquad 
    T_3 = \int_\Omega \chi_\ell K_{ij}w^i_\ell \partial_j p_\ell \,\mathrm{d}y,
\]
The proof of \eqref{eq.Q-est} is therefore a consequence of the bounds 
\[
  |\delta_hT_i(\tau)| \lesssim h^{2\alpha - 1}, \qquad \tau\in [t-h,t], \quad i\in\{1,2,3\}.
\]

\medskip 
\noindent\textit{Term $T_1$.} We have 
\[
  T_1= \sum_{r\geq h} \int_\Omega \partial_m(\chi_\ell K^r_{ij})u^m_\ell w^i_\ell w^j_\ell \,\mathrm{d}y. 
\]
On the support of $\chi_\ell K^r$, using space-time Hölder regularity for $u$ and the estimates on $w$ yields 
\[
  |\delta_h(u^m_\ell w^i_\ell w^j_\ell)| \lesssim h^{\alpha} r^{2\alpha} + h^\alpha r^\alpha \lesssim h^\alpha r^\alpha, \qquad \tau \in [t-h,t].
\]
It follows that 
\[
  |\delta_h(T_1)| \lesssim h^\alpha \sum_{r \geq h} r^{\alpha} \|\nabla(\chi_\ell K^r)\|_{L^1(\Omega)} \lesssim h^{\alpha} \sum_{r\geq h} r^{\alpha -1} \lesssim h^{2\alpha - 1}.
\]
Note that we have used $\alpha < 1$ and that the sum runs on  $r \in 2^{\mathbb{N}}h$.

\medskip 
\noindent\textit{Term $T_4$.} 
Start by integrating by parts, using that $\chi_\ell$ is compactly supported in $\Omega_\ell$:  
\[
  T_2 = - \sum_{r\geq h}\int_\Omega R^{jm}_\ell \partial_m(\chi_\ell K^r_{ij}w^i_\ell)\,\mathrm{d}y. 
\]
Recall that 
\[
  \|R_\ell\|_{L^{\infty}(\Omega_\ell)} \lesssim \ell^{2\alpha}, \qquad \|\nabla w_\ell\|_{L^{\infty}(\Omega_\ell)} = \|\nabla u_\ell\|_{L^{\infty}(\Omega_\ell)} \lesssim \ell^{\alpha -1}.
\]
It follows that 
\begin{align*}
  |T_2| &\lesssim \|R_{\ell}\|_{L^{\infty}(\Omega_\ell)} \sum_{r\geq h} \left(r^\alpha \|\nabla(\chi_\ell K^r)\|_{L^1(\Omega)} + \|\chi_\ell K^r\|_{L^1(\Omega)}\|\nabla w_\ell\|_{L^{\infty}(\Omega_\ell)}\right) \\ 
  & \lesssim \ell^{2\alpha} \sum_{r\geq h}(r^{\alpha-1} + \ell^{\alpha-1}) \\ 
  & \lesssim \ell^{2\alpha}h^{\alpha-1} + \ell^{3\alpha-1}(1+|\log h|).
\end{align*}
Since $\ell \sim h^{1+\frac{\alpha}{2}} \leq h$ the first term is controlled by $h^{2\alpha - 1}$, and since 
\[
  (1+\frac{\alpha}{2})(3\alpha-1) = 2\alpha -1 + \frac{\alpha}{2}(1+\frac{3}{\alpha})>2\alpha - 1,
\]
it follows that 
\[
  |T_2(\tau)| \lesssim h^{2\alpha-1}, \qquad \tau \in [t-h,t+h], 
\] 
so that 
\[
  |\delta_hT_2(\tau)| \lesssim h^{2\alpha-1} \qquad \tau \in [t-h,t], 
\]
which follows from the triangle inequality.

\medskip 

In order to deal with the term $T_3$ we will rely on the following lemma, which allow exploiting the regularities of both $w^i_\ell$ and $\partial_jp_\ell$. 

\begin{lemm}\label{lem.kernel-bounds}
Let $a,b \in (0,1)$ and $0< \ell \leq r$. Assume that $v \in C^a(\overline{\Omega})$ satisfies 
\[
  \|v\|_{C^{\alpha}(\overline{\Omega})} \lesssim 1, \qquad \|v\|_{L^{\infty}(\supp(\chi_\ell K_\ell))} \lesssim r^{a}. 
\]
Assume further that 
\[
  \|\chi_\ell K_r\|_{L^1(\Omega)} \lesssim 1, \qquad \|\nabla(\chi_\ell K_r)\|_{L^1(\Omega)} \lesssim r^{-1}.
\]
Then, for every $q\in C^b(\overline{\Omega})$, there holds
\begin{equation}
  \label{eq.toprove-lemma}
  \left\vert\int_\Omega \chi_\ell K_r v_\ell \partial_j q_\ell \,\mathrm{d}y \right\vert \lesssim \|q\|_{C^b(\overline{\Omega})} \sum_{\ell \leq \lambda \leq r} \lambda^{a+b-1},
\end{equation}
where the sum runs on dyadic scales between $\ell$ and $r$.
In particular: 
\begin{equation}
  \label{eq.touse-lemma}
  \left\vert\int_\Omega \chi_\ell K_r v_\ell \partial_j q_\ell \,\mathrm{d}y \right\vert \lesssim \|q\|_{C^b(\overline{\Omega})} \left\{ 
  \begin{array}{rcl}
  r^{a+b-1}, &\qquad& a+b>1, \\ 
  1 + \log\left(\frac{r}{\ell}\right), & \qquad& a+b=1,\\
  \ell^{a+b-1}&\qquad & a+b<1.
  \end{array}
  \right.
\end{equation}
\end{lemm}

\medskip 
\noindent\textit{Term $T_3$: case $\alpha \in [0,\frac{1}{2}]$.}
Apply \cref{lem.kernel-bounds} to 
\[
  (a,b)=(\alpha,\frac{3\alpha}{2}), \qquad (v,q)=(w,p).
\]
Using the (non-optimal) regularity $p \in L^{\infty}_t((0,T),C^{\frac{3\alpha}{2}}(\overline{\Omega}))$ we obtain 
\[
  |T_3(\tau)| \lesssim \sum_{r \geq h} \sum_{\ell \leq \lambda \leq r} \lambda^{\frac{5\alpha}{2}-1} \lesssim 
  \left\{
    \begin{array}{rcl}
    \ell^{\frac{5\alpha}{2}-1} (1+|\log h|), &\qquad&  \alpha < \frac{2}{5}, \\ 
    (1+|\log h|)^2&\qquad& \alpha = \frac{2}{5},  \\ 
    1, &\qquad& \alpha > \frac{2}{5}. 
    \end{array}
   \right.
\]
Again, since $\ell \sim h^{1+\frac{\alpha}{2}}$, and
\[
  (1+\frac{\alpha}{2})(\frac{5\alpha}{2}-1) = 2\alpha - 1 + \frac{5\alpha^2}{4} > 2\alpha -1, 
\]
if follows that for $\alpha \in (0,\frac{2}{5})$, we have
\[
    |T_3(\tau)| \lesssim h^{2\alpha - 1}, \qquad \tau \in [t-h,t+h], 
\]
and then 
\[
    |\delta_hT_3(\tau)| \lesssim h^{2\alpha-1}, \qquad \tau \in [t-h,t].
\]

If $\alpha=\frac{2}{5}$, then $2\alpha-1=-\frac{1}{5}$ and the same bounds holds because $(1+\log h)^{2} \lesssim h^{-\frac{1}{2}}=h^{2\alpha-1}$. Finally, the same bound holds when $\alpha \in (\frac{2}{5},1)$.

\medskip 
\noindent\textit{Term $T_3$: case $\alpha \in (\frac{1}{2},1)$.}
In this case, use that since $2\alpha-1>0$ we already know 
\[
    -\nabla p = Du \in C^{2\alpha-1}([0,T]\times \overline{\Omega}), 
\]
and therefore 
\[
    \|\nabla p_\ell\|_{L^{\infty}((0,T)\times \Omega_\ell)} \lesssim 1, \qquad \|\delta_h\nabla p_\ell(\tau)\|_{L^{\infty}(\Omega_\ell)} \lesssim h^{2\alpha -1}. 
\]
Decompose the temporal increment as 
\[
  \delta_h(w^i_\ell \partial_jp_\ell)(\tau) = \delta_h w^i_\ell(\tau) \partial_jp_\ell(\tau +h) + w^i_\ell(\tau) \partial_j(\delta_hp)_\ell (\tau), 
\]
and let $T_{31}$ and $T_{32}$ be the corresponding contributions to $\delta_hT_3$.

For the first term, using the temporal Hölder regularity of $w_\ell$, we bound 
\[
  |T_{31}(\tau)| \lesssim h^\alpha \sum_{r\geq h} \|\chi_\ell K^r\|_{L^1(\Omega)} \lesssim h^\alpha (1+|\log h|) \lesssim h^{2\alpha - 1}, 
\]
where we have used $\alpha < 1$. 

For the second term, use the temporal regularity of $\nabla p_\ell$ and the spatial estimates
\[
  \|w_\ell(\tau)\|_{L^{\infty}(\operatorname{supp}(\chi_\ell K^r))} \lesssim r^\alpha.
\]
We obtain
\begin{align*}
  |T_{32}(\tau)| & \lesssim h^{2\alpha -1}\sum_{r\geq h}\|\chi_\ell K^rw_\ell(\tau)\|_{L^1(\Omega)} \\ 
  &\lesssim h^{2\alpha-1}\sum_{r\geq h} r^\alpha \|\chi_\ell K^r\|_{L^1(\Omega)} \lesssim h^{2\alpha - 1} \sum_{r\geq h} r^{\alpha} \lesssim h^{2\alpha-1}. 
\end{align*}
Therefore, we have obtained 
\[
  |\delta_hT_3(\tau)| \lesssim h^{2\alpha -1}, \qquad \tau \in [t-h,t],  
\]
which imply, together with the estimates on $T_1, T_2$ and $T_4$ that 
\[
  |\delta_h^2P(t)| \les \int_{t-h}^t |\delta_h P'(\tau)|\,\mathrm{d}\tau \lesssim h h^{2\alpha -1} = h^{2\alpha}.
\]

\subsection{Proof of \cref{lem.kernel-bounds}}

In order to define the mollifications at scales $\lambda \in [\ell, r]$, extend $v$ and $q$ to $\mathbb{R}^2$, and assume that the extensions preserve the respective Hölder regularities. For simplicity, also assume that $\frac{r}{\ell}$ is a power of two. 
 
For $\lambda \leq r$ there holds
\[
  \|v_{\lambda}\|_{L^{\infty}(\operatorname{supp}(\chi_\ell K_r))} \lesssim r^a + \lambda^a \lesssim r^a. 
\]
Standard mollification estimates also provide
\[
  \|v_{\frac{\lambda}{2}} - v_\lambda\|_{L^{\infty}(\mathbb{R}^2)} \lesssim \lambda^a, \qquad \|\nabla v_\lambda\|_{L^{\infty}(\mathbb{R}^2)} \lesssim \lambda^{a - 1}, 
\]
\[
  \|q_{\frac{\lambda}{2}} - q_\lambda\|_{L^{\infty}(\mathbb{R}^2)} \lesssim \lambda^b \|q\|_{C^b(\overline{\Omega})}, \qquad \|\nabla q_\lambda\|_{L^{\infty}(\mathbb{R}^2)} \lesssim \lambda^{b - 1} \|q\|_{C^b(\overline{\Omega})}. 
\]
Use the telescoping identity 
\[
  v_\ell\partial_jq_\ell = v_r\partial_jq_r + \sum_{\ell < \lambda \leq r} (v_{\frac{\lambda}{2}}\partial_jq_{\frac{\lambda}{2}} - v_\lambda \partial_jq_\lambda), 
\]
we decompose 
\[
    \int_{\Omega} \chi_\ell K_r v_\ell \partial_jq_\ell \,\mathrm{d}y = I_r + \sum_{\ell < \lambda \leq r} J_\lambda.
\]
For the first term we bound 
\[
  |I_r| \leq \|\chi_\ell K_r\|_{L^1(\Omega)} \|v_r\|_{L^{\infty}(\operatorname{supp}(\chi_\ell K_r))}\|\nabla q_r \|_{L^{\infty}(\mathbb{R}^2)} \lesssim r^{a+b-1}\|q\|_{C^b(\overline{\Omega})}.
\]
For the other scales we use the identity:
\[
  v_{\frac{\lambda}{2}}\partial_jq_{\frac{\lambda}{2}} - v_\lambda \partial_jq_\lambda = (v_{\frac{\lambda}{2}}- v_{\lambda}) \partial_jq_{\frac{\lambda}{2}} + v_\lambda \partial_j(q_{\frac{\lambda}{2}}-q_\lambda).
\]
Integration by parts in the second term, and using that $\chi_\ell$ is compactly supported in $\Omega$, we get: 
\[
  J_\lambda = \int_{\Omega} \chi_\ell K_r (v_{\frac{\lambda}{2}}- v_{\lambda}) \partial_jq_{\frac{\lambda}{2}} \,\mathrm{d}y - \int_{\Omega}\partial_j(\chi_\ell K_rv_\ell)(q_{\frac{\lambda}{2}}-q_\lambda) \,\mathrm{d}y. 
\]
Therefore, using the standard mollification estimates one can bound:
\begin{align*}
  |J_\lambda| & \lesssim \lambda^{a+b-1}\|q\|_{C^b(\overline{\Omega})} \\ 
  &\qquad  + \lambda^b\|q\|_{C^b(\overline{\Omega})}\left(\|v_\ell\|_{L^{\infty}(\operatorname{supp}(\chi_\ell K_r))}\|\nabla (\chi_\ell K_r)\|_{L^1(\Omega)} + \|\chi_\ell K_r\|_{L^{1}(\Omega)}\|\nabla v_\ell\|_{L^\infty(\mathbb{R}^2)}\right) \\
  & \lesssim \|q\|_{C^b(\overline{\Omega})}(\lambda^{a+b-1} + \lambda^br^{a-1}).
\end{align*}
The conclusion follows from $a<1$ and $r^{a-1} \leq \lambda^{a-1}$, and summation in $\lambda$. 

The consequence stated in the lemma follows by summation of geometric series.

\section{Proof of \cref{theo.non-analyticity}}
\label{sec.yudovich}

We consider the incompressible Euler equations on $\mathbb{T}^2=(-\pi,\pi]^2$, which in terms of the vorticity $\omega = \curl u$ can be written as 
\begin{equation}
  \label{eq.euler-torus}
  \partial_t\omega + u \cdot \nabla \omega = 0, \qquad u = \nabla^\perp \Delta^{-1} \omega. 
\end{equation}

In this section the velocity field is assumed to have zero spatial average. Introduce the spaces
\[
  E_\infty = \{\omega \in L^{\infty}(\mathbb{T}^2), \int_{\mathbb{T}^2} \omega(x)\,\mathrm{d}x = 0\}, \qquad   E_0 = \{\omega \in C^0(\mathbb{T}^2), \int_{\mathbb{T}^2} \omega(x)\,\mathrm{d}x = 0\}.
\]

Given an initial vorticity $\omega^{\rm in} \in E_\infty$, denote by $u$ the associated Yudovich solution to the Euler equations, and $X_t(\omega^{\rm in},x)$ the particle trajectory issued from $x \in \mathbb{T}^2$: 
\[
  \begin{array}{rcl}
  \partial_t X_t(\omega^{\rm in},x) & = & u(t,X_t(\omega^{\rm in},x)) \\ 
  X_0(\omega^{\rm in},x)&=& x.  
  \end{array}
\]

By virtue of \cref{theo.smoothness}, the Taylor coefficients 
\[
  P_n(\omega^{\rm in},x) = \frac{1}{n!}\partial_t^n X_t(\omega^{\rm in},x)\vert_{t=0}
\]
are well-defined, and we denote by 
\begin{equation}
  \label{eq.radius-bc}
  \rho(\omega^{\rm in},x) = \left(\limsup_{n\to \infty} \left\vert \frac{1}{n!}\partial_t^nX_t(\omega^{\rm in},x) \vert_{t=0}\right\vert^{\frac{1}{n}}\right)^{-1},
\end{equation}
the radius of convergence of the Taylor series at $t=0$ of the trajectory issued from $x$. In particular if $\rho(\omega^{\rm in},x)=0$, then the corresponding trajectory is not real analytic at $t=0$.

Following \cite{Serfati1995Holomorphie,Serfati1995Structures} it is natural to look at the holomorphic extension of the particle trajectories to complex. In the aforementioned work this approach is used to establish analyticity of trajectories, but this can also be used to investigate singularities of the holomorphic extension. For this purpose we consider the Bahouri--Chemin stationary solution \cite{BahouriChemin1994}, whose vorticity writes 
\[
  \omega_*(x,y)= \operatorname{sgn}(x)\operatorname{sgn}(y), \qquad \mathbb{T}^2=(-\pi,\pi]^2.
\]
Let $0<r\ll 1$ and $A_r=(r,r)$, and denote $\rho_r=\rho(\omega_*,A_r)$, the radius of convergence of the Taylor series of the associated trajectory. Since the corresponding velocity field is real analytic in the interior of the first quadrant, the trajectory issued from $A_r$ is real analytic in a neighborhood of $t=0$. Equivalently the number $\rho_r$ is the supremum on all $R>0$ such that the corresponding trajectory can be extended holomorphically to $B_{\mathbb{C}}(0,R)$. Investigating the corresponding holomorphic differential equation, we prove: 

\begin{prop}\label{prop.BC-radius}
With the above notations, there exists $r_0 \in (0,1)$ and $C>0$ such that for all $r \in (0,r_0)$ there holds 
\[
  \rho_r \leq \frac{C}{|\log r|}.
\] 
\end{prop}

The above result does not by itself provide a trajectory which fails to be analytic in time. However, this non-uniform radius of analyticity evokes the results in \cite{Pringsheim1893,Boas1935} in which this is used to imply generic non-analyticity. In our problem however, we have dependence on $\omega^{\rm in}$ which lies in an infinite dimensional? Banach space. We use a general abstract Baire argument whose underlying mechanism is well-known, and related to the uniform boundedness principles for sequences of polynomials, essentially contained in \cite{BochnakSiciak1971Analytic,BochnakSiciak1971Polynomials}. 

\begin{prop}\label{prop.baire}
Assume that the particle trajectories associated with any initial vorticity $\omega^{\rm in} \in E_{\infty}$ are smooth in time, and let $P_n(\omega^{\rm in},a)$ and $\rho(\omega^{\rm in},a)$ defined as above. 
Assume further that 
\begin{enumerate}[(i)]
  \item For every $n\geq 1$, and $a \in \mathbb{T}^2$, the map $\omega^{\rm in} \mapsto P_n(\omega^{\rm in},a)$ is a homogeneous polynomial of degree $n$ on the space of smooth mean zero vorticities.
  \item For every $n\geq 1$ and $a \in \mathbb{T}^2$, the map $\omega^{\rm in} \mapsto P_n(\omega^{\rm in},a)$ is weakly-* continuous on bounded subsets of $E_\infty$.  
  \item There exists $\omega_* \in E_\infty$ and a sequence $\{a_j\}_{j\geq 1}$ in $\mathbb{T}^2$ such that 
  \[
    \rho(\omega_*,a_j) \underset{j\to \infty}{\longrightarrow} 0.
  \] 
\end{enumerate}
Then for either $E=E_\infty$ or $E=E_c$, and for every $a \in \mathbb{T}^2$, the set 
\[
  G_a = \{\omega^{\rm in} \in E  : \rho(\omega^{\rm in},a) = 0\}
\]
is a dense $G_\delta$ subset of $E$.
\end{prop}

\begin{proof}[Proof of \cref{theo.non-analyticity}]
In view of \cref{theo.smoothness}, the Taylor coefficients $P_n(\omega^{\rm in},a)$ are well-defined for any $\omega^{\rm in}\in E_{\infty}$ and $a\in \mathbb{T}^2$. The theorem follows from \cref{prop.baire} once we verify the three assumptions of the proposition. Since (\textit{iii}) is the content of \cref{prop.BC-radius}, it remains to establish (\textit{i}) and (\textit{ii}).

\medskip 
\noindent\textit{Polynomial dependence on the initial vorticity.} We show (\textit{i}). 

Differentiating $\partial_t u = \mathbb{P}(u\cdot \nabla u)$, where $\mathbb{P}$ is the Leray projector, gives 
\[
  \partial_t^{j+1} u = - \mathbb{P}\sum_{\ell=0}^j \binom{j}{\ell} \partial_t^{\ell} u \cdot \nabla \partial_t^{j-\ell}u.
\]
Note that this computation is justified by smoothness of the initial data considered.

Since $u(0)=\nabla^\perp\Delta^{-1}\omega^{\rm in}$ is linear in the initial vorticity, it follows by induction on $j$ that the map $\omega^{\rm in} \mapsto \partial_t^j u(0)$ a homogeneous polynomial of degree $j+1$. Then, commuting $D$ with $\partial_t^j$ we have 
\begin{align*}
  \partial_t^j D^{k+1} u &= \partial_t^j(\partial_t D^k u + u\cdot \nabla D^k u) \\ 
  & = \partial_t^{j+1} D^ku + \sum_{\ell = 0}^j \binom{j}{\ell} \partial_t^\ell u \cdot \nabla \partial_t^{j-\ell} D^k u.
\end{align*} 
It follows by induction on $k$ that for every $j,k\geq 0$, the map $\omega^{\rm in} \mapsto \partial_t^j D^k u(0) = (n+1)! P_{n+1}(\omega^{\rm in},a)$ is a homogeneous polynomial of degree $j+k+1$.

\medskip 
\noindent\textit{Weak-* continuity of the Taylor coefficients.} We show (\textit{ii}). 
Let $M>0$ and let $\{\omega_m^{\rm in}\}_{m\geq 1}$ be such that $\omega_m^{\rm in} \to^* \omega^{\rm in}$ in $L^{\infty}(\mathbb{T}^2)$ and $\|\omega_m^{\rm in}\|_{L^{\infty}} \leq M$. Let $u^m$ (resp. $u$) be the associated mean-zero Yudovich velocity field and $X^m$ the corresponding flow (resp. $X$), which satsifiy in particular 
\[
  \|u^m\|_{L^{\infty}((0,T),C^{\alpha})} \leq C(\alpha)M, \qquad \alpha \in (0,1).
\]
Since $\partial_t u^m = - \mathbb{P}\di (u^m \otimes u^m)$ we also have 
\[
  \|\partial_t u^m\|_{L^{\infty}((0,T),H^{-1})} \leq CM^2
\]
These two estimates imply that $\{u^m\}_{m\geq 1}$ is relatively compact in $C^0([0,T]\times \mathbb{T}^2)$. Indeed, if $\eta_\varepsilon$ is a standard mollifying kernel, we have 
\[
  \|u_\varepsilon^m(t)-u^m(t)\|_{L^{\infty}} \lesssim \varepsilon^\alpha, 
\]
and 
\[
  \|u_\varepsilon^m(t)-u_\varepsilon^m(s)\|_{L^{\infty}} \lesssim \|\eta_\varepsilon\|_{H^1}\|u^m(t)-u^m(s)\|_{H^{-1}} \lesssim \varepsilon^{-2}|t-s|, 
\]
so that by optimization in $\varepsilon$ we have 
\[
  \|u^m(t)-u^m(s)\|_{L^{\infty}} \lesssim \varepsilon^\alpha + \varepsilon^{-2}|t-s| \lesssim |t-s|^{\frac{\alpha}{2+\alpha}}.
\]
The claimed compactness is now a consequence of the Arzelà--Ascoli theorem. 

We now pass to the limit in the Euler equations along a suitable subsequence, and find a weak solution with initial vorticity $\omega^{\rm in}$, which combined with the uniform bounds for $\curl u^m \in L^{\infty}((0,T)\times \mathbb{T}^2)$ yield that the limiting solution lies in the Yudovich class, and by uniqueness in this class, any limits points coincide with $u$, that is, the whole sequence converge:
\[
 u^m \to u, \qquad \text{in } C^0([0,T]\times \mathbb{T}^2).
\]
Since the trajectories $X_\cdot^m(a)$ are uniformly Lipschitz, they are relatively compact in $C^0([0,T])$, so that passing to the limit in 
\[
  X_t^m(a)=a+\int_0^t u^m(\tau,X_\tau^m(a))\,\mathrm{d}\tau, 
\]
and uniqueness of the trajectories associated with $u$, we infer that 
\[
  X_\cdot^m(a) \to X_\cdot(a) \qquad \text{in } C^0([0,T]). 
\]
Next, write 
\[
  \partial_t^{k+1}X_t^m(a) = D_m^k u^m(t,X_t^m(a)), \qquad D_m=\partial_t + u^m\cdot \nabla.
\]
Recall the quantitative estimates from \cref{theo.Dk-regularity} which write 
\[
  \|D_m^k u^m\|_{L^{\infty}((0,T)\times \mathbb{T}^2)} \leq C(k,M,T), 
\]
we deduce that the sequence of trajectories $\{X^m_\cdot (a)\}_{m\geq 1}$ is bounded in $C^{n+1}([0,T])$ so that the convergence $X_\cdot^m(a) \to X_\cdot(a)$ holds in the space $C^n([0,T])$, and in particular we infer 
\[
  P_n(\omega_m^{\rm in},a) = \frac{1}{n!}\partial_t^n X_t^m(a)\vert_{t=0} \to \frac{1}{n!}\partial_t^n X_t(a) \vert_{t=0} = P_n(\omega^{\rm in},a), 
\]
which establishes (\textit{ii}).
\end{proof}

\subsection{Proof of \cref{prop.BC-radius}}

The information on the Bahouri--Chemin stationary solution that will be used in the proof of the proposition is contained in the following lemma. 

\begin{lemm}\label{lem.BC-properties}
Let $\psi$ be the stream function associated with the Bahouri--Chemin solution, i.e., the zero-average solution to 
\[
  \Delta \psi(x,y) = \operatorname{sgn}(x)\operatorname{sgn}(y), 
\]
where the right-hand side is understood as $2\pi$ - periodic in each variable.

There exists $r_0>0$, and a real-analytic function $h$ on $B(0,r_0)$ such that for every $(x,y) \in B(0,r_0) \setminus \{(0,0)\}$, there holds 
\begin{equation}
  \label{eq.stream-quadrant}
  \partial^2_{xy}\psi (x,y) = \frac{1}{\pi} \log (x^2+y^2) + h(x,y). 
\end{equation}
Moreover, the function $h$ satisfies: 
\begin{equation}
  \label{eq.stream-sym}
  h(x,y)=h(y,x)=h(-x,y)=h(x,-y) = h(0,0) + \mathcal{O}(x^2+y^2).
\end{equation}
\end{lemm}

\begin{proof}
Around the origin there holds 
\[
  \Delta \psi(x,y)=\operatorname{sgn}(x)\operatorname{sgn}(y), 
\]
so that
\[
  \Delta \partial^2_{xy}\psi = \partial_{xy}^2(\operatorname{sgn} \otimes \operatorname{sgn}) = 4\delta_{(0,0)}.
\]
Since 
\[
  \Delta\left(\frac{1}{\pi} \log(x^2+y^2)\right) = 4\delta_{(0,0)},
\]
so that $h(x,y)=\partial_{xy}^2\psi(x,y)-\frac{1}{\pi}\log(x^2+y^2)$ is harmonic in a neighborhood of the origin, and by the Weyl's lemma and the analyticity of harmonic functions, $h$ is a real analytic function in that neighborhood.

The symmetry properties follow from that of $\Delta$ and the considered vorticity on $\mathbb{T}^2$.
\end{proof}

\begin{proof}[Proof of \cref{prop.BC-radius}]
Consider the trajectory issued from $A_r=(r,r)$:
\[
  \begin{array}{rcl}
  \dot x &=& - \partial_y\psi(x,y) \\ 
  \dot y &=& \partial_x \psi(x,y),
  \end{array} \qquad (x(0),y(0))=(r,r). 
\]
Since $\psi$ is real-analytic in a neighborhood of $A_r$ it admits a local holomorphic extension to complex variables $(x,y)\in \mathbb{C}^2$. By the Cauchy--Lipschitz theorem for holomorphic differential equations, the trajectory also admits local holomorphic extension to complex times $t \in B_\mathbb{C}(0,\varepsilon)$. We will in fact only need to consider purely imaginary times $t=i\tau$ for $\tau \in \mathbb{R}$, which transforms the hyperbolic flow to rotation. 

Recall from \cref{lem.BC-properties} that in the first quadrant, near the origin there holds 
\[
  \Delta \psi = 1, \qquad \partial_{xy}^2 \psi(x,y)=\frac{1}{\pi} \log(x^2+y^2) + h(x,y),
\]
where $h$ is real analytic in a neighborhood of the origin. Since $\psi(x,y)=\psi(y,x)$, and that $\nabla \psi$ is continuous and vanishes at the origin.

Write $(\mathrm{x}(\tau),\mathrm{y}(\tau))=(x(i\tau),y(i\tau))$, which solves 
\[
  \begin{array}{rcl}
  \dot{\mathrm{x}} &=& -i\partial_{\mathrm{y}}\psi(\mathrm{x},\mathrm{y}) \\ 
  \dot{\mathrm{y}} &=& i\partial_{\mathrm{x}} \psi(\mathrm{x},\mathrm{y}),
  \end{array} \qquad (\mathrm{x}(0),\mathrm{y}(0))=(r,r). 
\]
We show that this trajectory develops a singularity at a time $\tau_r \lesssim |\log r|^{-1}$, which implies $\rho_r\leq \tau_r$, as claimed.

The symmetry $\psi(x,y)=\psi(y,x)$ and the fact that $\psi$ is real-valued when evaluated are real couples $(x,y)$ shows that $\overline{\mathrm{x}(\tau)}=\mathrm{y}(\tau)$, so that we can therefore write $\mathrm{x}=a+ib$ and $\mathrm{y}=a-ib$ with $(a,b)\in\mathbb{R}^2$. Since 
\[
  \mathrm{x}^2+\mathrm{y}^2 = (a+ib)^2+(a-ib)^2=2(a^2-b^2) = 2(a-b)(a+b),
\]
we introduce the new variables $Q=a+b$, $P=a-b$, and these variables satisfy $\mathrm{x}^2+\mathrm{y}^2 = 2QP$ and since 
\[
  \mathrm{x} = \frac{1+i}{2}Q + \frac{1-i}{2}P, \qquad \mathrm{y} = \frac{1-i}{2}Q + \frac{1+i}{2}P, 
\] 
the system becomes 
\[
  \begin{array}{rcl}
  \dot Q &=& - \partial_P H(Q,P) \\
  \dot P &=& \partial_Q H(Q,P), 
  \end{array}
  \qquad (Q(0),P(0)) = (r,r),
\]
with 
\[
  H(Q,P)= \psi\left(\frac{1+i}{2}Q + \frac{1-i}{P}, \frac{1-i}{2}Q + \frac{1+i}{2}P\right). 
\]

Next, we work in polar coordinates $(Q,P)=(R\cos \theta, R\sin \theta)$ with initial conditions $(R(0),\theta(0))=(\sqrt{2}r,\frac{\pi}{4})$. We compute: 
\begin{align*}
    \frac{\dot R}{R} &= \frac{Q\dot Q + P \dot P}{R^2} = \frac{P\partial_Q H - Q\partial_P H}{R^2} \\ 
    \dot \theta &= \frac{Q\dot P - P\dot Q}{R^2} = \frac{Q\partial_Q H + P\partial_P H}{R^2}. 
\end{align*}
Then, we have to compute the partial derivatives of $H$. Remark that as long as the trajectory remains in $\{Q>0, P>0\}$, there holds 
\[
  \partial^2_{QP}H = \frac{1}{2}(\partial_x^2+\partial_x^2)\psi = \frac{1}{2}. 
\]
Integrating this identity and using $H(Q,P)=H(P,Q)$, we infer that there exists a real-analytic function $F$ such that 
\[
  \begin{array}{rcl}
  \partial_Q H(Q,P) &= & F(Q) + \frac{P}{2} \\ 
  \partial_P H(Q,P) &= & F(P) + \frac{Q}{2}.
  \end{array}
\]
Evaluating the first identity for $Q=P=z$ and using the symmetry of $\psi$ we find 
\[
  F(z)=\partial_QH(z,z)-\frac{z}{2} = \partial_x \psi(z,z) - \frac{z}{2} 
\]
which defined a real-analytic function on some interval $(0,\delta)$ for some small enough $\delta >0$. By continuity of $\nabla \psi$ and $\nabla \psi(0,0)=0$, we infer $F(z) \to 0$ as $z \to 0^+$. 

Since $\partial_x^2\psi (z,z)=\partial_y^2\psi(z,z)=\frac{1}{2}$ on the first bisector, we obtain 
\[
  F'(z) = \partial_x^2\psi(z,z) + \partial_{xy}^2\psi(z,z) - \frac{1}{2} = \partial_{xy}^2 \psi(z,z) = \frac{1}{\pi} \log(2z^2) + h(z,z) =  \frac{2}{\pi} \log(z) + \mathcal{O}(1), 
\]
and therefore 
\[
  F(z)=\frac{2}{\pi}z\log z + \mathcal{O}(z), \qquad z \in (0,\delta).
\]

From the previous estimates on $F$, we deduce that the system 
\[
  \begin{array}{rcl}
  \dot Q &=& - F(P) - \frac{Q}{2} \\ 
  \dot P &=& F(Q) + \frac{P}{2}, 
  \end{array}
\]
is an analytical continuation of the complexified trajectory restricted to the imaginary time axis for as long as $(Q,0)$ remains in $(0,\delta)^2$. 

We can now compute the evolution of the polar variables $(R,\theta)$: 
\begin{multline*}
  \frac{\dot R}{R} = \frac{PF(Q) - QF(P)}{R^2} + \frac{P^2-Q^2}{2R^2} = \frac{2}{\pi} \frac{QP}{R^2} \log\left(\frac{Q}{P}\right) + \mathcal{O}(1) \\ 
  = \frac{2}{\pi} \cos \theta \sin \theta \log\left(\frac{1}{\tan \theta}\right) + \mathcal{O}(1) = \mathcal{O}(1), 
\end{multline*}
and 
\begin{align*}
  \dot\theta &= \frac{QF(Q)+PF(P)+QP}{R^2} \\
  & = \frac{2}{\pi} \frac{Q^2\log Q + P^2\log P}{R^2} + \mathcal{O}(1) \\ 
  &= \frac{2}{\pi}\left(\log R + \cos^2 \theta \log \cos \theta + \sin^2\theta \log \sin \theta \right) + \mathcal{O}(1)= \frac{2}{\pi} \log R + \mathcal{O}(1).
\end{align*}
Therefore, we arrive at 
\[
  \begin{array}{rcl}
  \frac{\mathrm{d}}{\mathrm{d}\tau} \log R &=& \mathcal{O}(1), \\ 
  \frac{\mathrm{d}\theta}{\mathrm{d}\tau} &=& \frac{2}{\pi}\log R \mathcal{O}(1),
  \end{array}
\]
which gives 
\[
 c r e^{-C\tau} \leq R(\tau) \leq C r e^{C\tau} 
\]
after integration in $\tau$. In particular, if $r$ is small enough, the corresponding trajectory cannot exist $\{Q=\delta\}$ or $\{P=\delta\}$ before time $\tau = \mathcal{O}(1)$. Since as long as $\tau \leq \mathcal{O}(1)$, we have $R(\tau) \approx r$, it follows that 
\[
  \dot \theta = - \frac{2}{\pi}|\log r| + \mathcal{O}(1), 
\]
which gives $\dot \theta \leq -\frac{1}{\pi}|\log r|$ for small $r$. Integrating gives that the trajectory reaches $\{\theta=0\}$ at a time 
\[
  \tau_r \leq \frac{C}{\log r} < 1, 
\]
By continuity there holds $(Q(\tau_r),P(\tau_r))=(cr,0)$ for some numerical constant $c$. Since $F(0)=0$, this implies  
Since 
\[
  \dot P(\tau) = F(Q(\tau)) + \frac{P(\tau)}{2} \underset{\tau \to \tau_r^{-}}{\longrightarrow} F(Q(\tau_r)) < 0, 
\]
where the last inequality holds for sufficiently small $r$. Also, 
\[
  \dot Q(\tau) = - F(P(\tau)) - \frac{Q(\tau)}{2} \underset{\tau \to \tau_r^{-}}{\longrightarrow}  - \frac{Q(\tau_r)}{2}. 
\]
Finally, since $F'(z) \to - \infty$ as $z \to 0^+$, we also have 
\[
   \ddot Q = - F'(P)\dot P - \frac{\dot Q}{2}  \underset{\tau \to \tau_r^{-}}{\longrightarrow} - \infty.
\]
We can now deduce that the trajectory $(Q,P)$ cannot be extended as a $C^2$ curve at $\tau = \tau_r$, i.e. the original trajectory cannot be extended homolorphically around $t=i\tau_r$.
This proves 
\[
  \rho_r \leq \tau_r \leq \frac{C}{|\log r|}. \qedhere 
\]
\end{proof}

\subsection{Proof of \cref{prop.baire}}

Inspired by \cite{BochnakSiciak1971Analytic,BochnakSiciak1971Polynomials}, the central abstract lemma that we use is the following.

\begin{lemm}\label{lem.alte}
Let $E$ be a real Banach space, $F$ be a normed vector space and for every $n\ge 1$, $P_n : E \to F$ be a continuous homogeneous polynomial of degree $n$. For every $x \in E$ let 
\[
  \rho(x)=\left(\limsup_{n\to \infty} \|P_n(x)\|_F^{\frac{1}{n}}\right)^{-1} 
\]
be the radius of convergence of the power series 
\[
  \sum_{n\geq 1} t^n P_n(x) = \sum_{n\geq 1} P_n(tx).
\]
Then there is the following alternative:
\begin{enumerate}[(i)]
  \item There exists $c>0$ such that $\rho(x) \geq \frac{c}{\|x\|_E}$ for all $x \in E\setminus\{0\}$.
  \item The set $G=\{x \in E : \rho(x) = 0\}$ is a $G_\delta$ dense subset of $E$. 
\end{enumerate}
\end{lemm}

\begin{proof}[Proof of \cref{prop.baire}]
By translation invariant of the Euler equations on $\mathbb{T}^2$ it suffices to establish the conclusion for $a=0$ by considering $G_a=\tau_{-a}G_0$, where $\tau_a$ stands for the spatial translation by $a$.

By assumption (\textit{iii}) the exists a bounded sequence in $E_\infty$ given by $\omega_j = \tau_{a_j}\omega_*$. By translation invariance $\rho(\omega_j,0)=\rho(\omega_*,a_j) \to 0$. Using $\|\omega_j\|_{L^\infty}=\|\omega_*\|_{L^{\infty}}$ we infer that 
\[
  \inf_{\substack{\omega \in E_\infty \\ \|\omega\|_{L^{\infty}} \leq \|\omega_*\|_{L^{\infty}}}} \rho(\omega,0) = 0.
\]
This prevents alternative (\textit{i}) of \cref{lem.alte}, so that if follows that
\[
  G_0=\{\omega \in E_\infty : \rho(\omega,0) = 0\} 
\]
is a $G_\delta$ dense subset of $E_\infty$. 

For the case $E=E_c$, assume by contradiction  that alternative (\textit{i}) holds on $E_c$. Then by the proof of \cref{lem.alte}, there is a constant $C>0$ such that 
\[
  |P_n(\omega,0)| \leq C^n \|\omega\|^n_{L^{\infty}}, \qquad \omega \in E_c, \quad n \geq 1. 
\]
Using mollification and assumption (\textit{ii}), this inequality extends to $\omega \in E_\infty$, which contradicts (\textit{iii}). Therefore, alternative (\textit{ii}) of \cref{lem.alte} proves that
\[
  G_0=\{\omega \in E_c : \rho(\omega,0)=0\}
\]
is a dense $G_\delta$ subset of $E_c$.
\end{proof}

\begin{proof}[Proof of \cref{lem.alte}]
We have  
\[
  E \setminus G = \bigcup_{m\geq 1} F_m = \bigcup_{m\geq 1} \bigcap_{n\geq 1} \{x\in E : \|P_n(x)\|_{F} \leq m ^n\}. 
\]
By continuity of the $P_n$, each $F_m$ is closed, so in particular $G$ is a $G_\delta$ set of $E$.

Assume that (\textit{ii}) does not hold. By the Baire theorem we can fix $m \geq 1$ such that $F_m$ has nonempty interior. In other words, there is $x_0\in E$ and $r>0$ such that 
\[
  \|P_n(x)\|_{F} \leq m^n, \qquad x\in B_E(x_0,r), \quad n\geq 1.
\]
Next, we exploit the polynomial structure of $P_n$. 
Let $v \in B_E(0,1)$ and consider the one variable polynomial $q_n(s) = P_n(x_0+sv)$. Since $P_n$ is homogeneous, the coefficient of $s^n$ in $q_n$ is $P_n(v)$, so we can write
\[
  q_n(s) = \sum_{k=0}^n c_{k,n}s^k, \qquad c_{n,n} = P_n(v),
\]
and $\|q_n(s)\|_F \leq m^n$ for all $|s|\leq r$. 

Using Taylor's formula we have 
\[
  \|P_n(v)\|_F = \frac{1}{n!}\|q_n^{(n)}(0)\|_F \leq \frac{1}{n!}\left(\frac{2n}{r}\right)^n \|q_n\|_{L^{\infty}([-r,r])} \leq \left(\frac{Cm}{r}\right)^n.
\]
The two last inequalities follow from the Bernstein inequalities for polynomials \cite[Theorem 3]{Sroka2022}, and the preceding inequality.

Finally, by homogeneity of $P_n$, it follows that 
\[
  \|P_n(x)\|_{F} \leq \left(\frac{Cm}{r}\|x\|_E\right)^n,
\]
which implies $\rho(x) \geq \frac{r}{Cm \|x\|_E}$ for $x\neq 0$.
\end{proof}

\appendix

\section{Weak traces}
\label{app.traces}

In this appendix, we prove the following. We refer also to related works \cite{CDIN26,CCT19} where weak normal traces are considered.

\begin{lemm}\label{lem.weak-equiv}
Let $V \in L^1(\Omega, \mathbb{R}^2)$ be such that $\di V \in L^1(\Omega)$ and let $g \in L^1(\partial\Omega)$. Then the following are equivalent: 
\begin{enumerate}
  \item (Boundary layer trace) For all $\phi \in C^{\infty}(\overline{\Omega})$, and all nonnegative $\eta \in C^{\infty}_c((-2,-1))$ of integral one, 
  \[
    \langle V, \phi\eta_\varepsilon \circ \rho \nabla \rho \rangle \underset{\varepsilon \to 0}{\longrightarrow} \int_{\partial\Omega} g\phi \,\mathrm{d}S,
  \] 
  where $\eta_\varepsilon=\varepsilon^{-1}\eta(\varepsilon^{-1}\cdot)$.
  \item (Green trace) For all $\phi \in C^{\infty}(\overline{\Omega})$ there holds 
  \[
    \int_\Omega V \cdot \nabla \phi \,\mathrm{d}x  + \int_\Omega (\di V) \phi \,\mathrm{d}x = \int_{\partial\Omega} g \phi \,\mathrm{d}S.
  \] 
\end{enumerate}
\end{lemm}

\begin{proof}
We use the cutoff function $\chi_\varepsilon(s)=\int_s^0 \eta_\varepsilon(\tau)\,\mathrm{d}\tau$, so that $0\leq \chi_\varepsilon \leq 1$ and 
\[
  \chi_\varepsilon(s)= \left\{\begin{array}{rcl}
  1 & \text{ if} & s \leq - 2\varepsilon \\ 
  0 & \text{ if} & s \geq - \varepsilon. 
  \end{array}\right.
\]
Extend $\chi_\varepsilon \circ \rho$ by $1$ outside a boundary collar. Then $\nabla(\chi_\varepsilon \circ \rho) = - \eta_\varepsilon \circ \rho \nabla\rho$ and since $\phi\chi_\varepsilon \circ\rho $ is smooth, and compactly supported in $\Omega$, we have 
\[
  \int_{\Omega} (\di V) \phi\chi_\varepsilon \circ \rho \,\mathrm{d}x = - \int_\Omega \chi_\varepsilon \circ \rho V \cdot\nabla\phi \,\mathrm{d}x + \int_\Omega \phi \eta_\varepsilon \circ \rho V \cdot \nabla\rho \,\mathrm{d}x, 
\]
so that 
\[
  \int_\Omega \phi\eta_\varepsilon \circ \rho V \cdot \nabla \rho \,\mathrm{d}x = \int_{\Omega} \chi_\varepsilon \circ \rho (V \cdot \nabla \phi + \phi \di V) \,\mathrm{d}x. 
\]
Since $\chi_\varepsilon \circ \rho \to 1$ pointwise in $\Omega$, and is bounded by $1$, the dominated convergence theorem yields the claimed equivalence. 
\end{proof}

\section{Proof of \cref{lem.approx1}}
\label{sec.approx}

\begin{proof}[Proof of \cref{lem.approx1}]
The construction is in essentially contained in \cite[Section 3.1]{BardosTiti2022} (see also \cite{KatoMitreaPonceTaylor2000}), the quantitative estimates following from their construction. Indeed, consider the stream function $\psi \in C^{1,\alpha}(\overline{\Omega})$ such that 
\[
  v = \nabla^\perp \psi, \qquad \|\psi\|_{C^{1,\alpha}(\overline{\Omega})} \lesssim \|v\|_{C^\alpha(\overline\Omega)}, 
\]
and $\psi\vert_{\partial\Omega} = 0$. Let $\chi$ be a cutoff supported in a tubular neighborhood of the boundary and equal to $1$ near the boundary. Write
\[
  \psi = \psi_b + \psi_i= \chi \psi + (1-\chi)\psi. 
\]  
Define $\psi_{i,h} = \eta_h * \psi_i$, where $\eta_h=h^{-2}\eta(\frac{\cdot}{h})$ is a standard mollification. The function $\psi_b$ is regularized in normal coordinates. In the considered tubular neighborhood, consider the normal coordinates $(s,\theta)$ where $s$ is the distance to the boundary and $\theta$ the arclength parametrization of the boundary. As $\psi_b(0,\theta)=0$ we can consider the odd extension $\tilde{\psi}_b$, which is $C^{1,\alpha}$. 
We now define $\psi_{b,h} = \eta_h * \tilde{\psi}_b$ with a radial mollifier. We still have $\psi_{b,h}(0,\theta)=0$. We set $\psi_h = \psi_{b,h} + \psi_{i,h}$, and $v_h=\nabla^\perp \psi_h$, which is smooth, divergence-free and tangent to the boundary. Standard mollification estimates provide us with 
\[
  \|\psi - \psi_h\|_{C^1} \lesssim h^\alpha  \|\psi\|_{C^{1,\alpha}}, \qquad \|\nabla^{m+1}\psi_h\|_{L^{\infty}} \lesssim h^{\alpha - m}\|\psi\|_{C^{1,\alpha}},
\]
from which the claimed estimate directly follow.
\end{proof}

\section{The pressure equation}
\label{sec.pressure-eq}

The following was learned in a discussion with Luigi De Rosa, and is reproduced below. This complements \cite[Section 2.1, Section 6.1]{DRLS24} as to the link between the formulation of the pressure equation in \cite{DRLS24} and \cite{BardosBoutrosTiti2025}.

Let $\nu$ denote its outward unit normal to the smooth simply connected domain $\Omega$.
In a sufficiently small interior tubular neighborhood of $\Omega$, write
\[
  x=y-s\nu (y),\qquad y \in \partial \Omega, \quad 0\leq s<s_0,
\]
and extend $\nu$ constantly along the normal direction. Thus, $\nabla \nu$ is well-defined in the tubular neighborhood. For a function $f \in C^0(\overline\Omega)$, we define $f_s(y)=f(y-s\nu(y))$.

\begin{lemm}[Equivalence of the pressure formulations]\label{lem.pressure-equations}
Assume that 
\[
 u\in C(\overline\Omega,\mathbb R^d),\qquad p\in C(\overline\Omega), \qquad \operatorname{div}u=0\ \text{in }\mathcal{D}'(\Omega),\qquad
 u\cdot \nu=0\ \text{on } \partial \Omega, 
\]
and let $P=p+(u\cdot \nu)^2$ be a \emph{modified pressure}, defined in a tubular neighborhood of $\partial\Omega$ using the normal extension introduced above.
Then the following statements are equivalent.
\begin{enumerate}[(i)]
  \item (Weak pressure formulation) For every $\varphi\in C^2(\overline\Omega)$,
  \begin{equation}\label{eq:dls}
    -\int_\Omega p\,\Delta\varphi \,\mathrm{d}x +\int_{\partial\Omega}p\,\partial_\nu\varphi dS =\int_\Omega (u\otimes u):D^2\varphi \,\mathrm{d}x.
  \end{equation}
  \item (Weak Neumann formulation) For every $\varphi \in C^2(\overline{\Omega})$ satisfying $\partial_\nu \varphi = 0$ on $\partial\Omega$, 
  \[
    - \int_\Omega p \Delta \varphi \,\mathrm{d}x = \int_\Omega (u\otimes u) : D^2 \varphi \,\mathrm{d}x. 
  \]
  \item (Interior and boundary equations) There holds
  \begin{equation}\label{eq:interior}
    -\Delta p=\operatorname{div} \operatorname{div}(u\otimes u) \qquad \text{in }\mathcal{D}'(\Omega), 
  \end{equation}
  and moreover, for some $s_0>0$, 
  \[
    P_s\in C^1([0,s_0),H^{-2}(\partial\Omega))
  \]
  and 
  \begin{equation}\label{eq:bt}
    -\left.\partial_s P_s\right|_{s=0} =\left.(u\otimes u:\nabla \nu)\right|_{\partial\Omega} \qquad\text{in } H^{-2}(\partial\Omega).
  \end{equation}
  Since $-\partial_s$ corresponds to the outward normal derivative, \eqref{eq:bt} is precisely the \emph{very weak boundary condition}
  \[
    \partial_\nu \left(p+(u\cdot \nu)^2\right) = (u\otimes u) : \nabla \nu. 
  \]
\end{enumerate}
Furthermore, if any of the preceding conditions holds and if $u, p \in C^\alpha(\overline{\Omega})$ for some $\alpha \in (0,1)$, then $P_s \in C^{1,\alpha}([0,s_0),H^{-2}(\partial\Omega))$. 

If additionally $\alpha > \frac{1}{2}$, then the weak normal derivative of the pressure itself is well-defined and satisfies 
\[
  -\partial_s p \vert_{s=0} = (u\otimes u):\nabla \nu, \qquad \text{in } H^{-2}(\partial\Omega). 
\] 
Finally, for a given velocity field $u$, a pressure $p$ satisfying one of these equivalent formulations is uniquely defined upon imposing zero-average condition.
\end{lemm}

\begin{proof}
Let $d(x)=\operatorname{dist}(x,\partial\Omega)$. In a sufficiently small interior tubular neighborhood of $\partial\Omega$, we have $\nabla d=-\nu$ and $D^2d = -\nabla \nu$. For convenience write $F=u\otimes u$. Given $\psi\in C^\infty(\partial\Omega)$, extend it by $\Psi(y-s\nu(y))=\psi(y)$, so that in particular $\nu \cdot\nabla\Psi=0$.

For $h\in C_c^{\infty}([0,s_0))$, consider the function $\varphi=\Psi h(d)$, extended by zero outside the tubular neighborhood. A direct computation provides us with  
\begin{align}
  p\Delta\varphi+ F:D^2\varphi ={}& P\Psi h''(d) \\ 
  & - \left[(p\div \nu +F:\nabla \nu)\Psi+ 2 (u\cdot \nu)(u\cdot\nabla\Psi)\right]h'(d)\notag\\
 &+\left(p\Delta\Psi+F:D^2\Psi\right)h(d).
 \label{eq:product}
\end{align}
For $s\in[0,s_0)$, and $\Sigma_s=\{x \in \Omega : d(x)=s\}$, define the quantities 
\[
  A(s)=\int_{\Sigma_s}P\Psi \,\mathrm{d}S, \qquad  B(s)=-\int_{\Sigma_s}\left[(p\di \nu +F : \nabla\nu)\Psi +2(u\cdot \nu)(u\cdot\nabla\Psi)\right] \,\mathrm{d}S,
\]
and
\[ 
  C(s) =\int_{\Sigma_s}\left(p\Delta\Psi+F:D^2\Psi\right)\,\mathrm{d}S.
\]
These functions are continuous on $[0,s_0]$. 
Note that we have 
$A(0)=\int_{\partial\Omega}p\psi \,\mathrm{d}S$ since $u\cdot \nu\vert_{\partial\Omega}=0$. Moreover, $\partial_\nu\varphi \vert_{\partial\Omega}=-\psi h'(0)$. Therefore, by the co-area formula and \eqref{eq:product}, one obtains 
\begin{equation}
  \label{eq:one-d}
  \int_0^{s_0}\left(Ah''+Bh'+Ch\right)\,\mathrm{d}s = -A(0)h'(0).
\end{equation}
We are now ready to show the equivalence of the three formulations.

\medskip 
\noindent\textit{(i) $\Longrightarrow$ (ii).} This follows directly by testing with test functions $\varphi$ that satisfy $\partial_\nu \varphi \vert_{\partial\Omega} = 0$. 

\medskip 
\noindent\textit{(ii) $\Longrightarrow$ (iii).} Testing with compactly supported functions yields the interior pressure equation. 

Now, test (\textit{ii}) with $\varphi=\Psi h \circ d$, where $h \in C^{\infty}_c([0,s_0))$ satisfies $h'(0)=0$. We then have: 
\[
  \int_0^{s_0} (Ah'' + Bh' +Ch) \,\mathrm{d}s = 0.
\]
Taking $h$ compactly supported in $(0,s_0)$ we infer 
\[
  A'' - B' + C = 0, \qquad \text{in } \mathcal{D}'((0,s_0)). 
\]
Since $B$ and $C$ are continuous, it follows that $A$ is continuously differentiable (up to $s=0$), and that for some constant $c$, 
\begin{equation}\label{eq:derivative}
  A'(s)-B(s)=c-\int_0^s C(t)\,\mathrm{d}t.
\end{equation}
Integrating by parts, we obtain that for arbitrary $h\in C_c^\infty([0,s_0))$, there holds 
\begin{align*}
  \int_0^{s_0} (Ah'' + Bh' +Ch) \,\mathrm{d}s & = - A(0)h'(0) - \int_0^{s_0}(A'-B)h\,\mathrm{d}s + \int_0^{s_0} Ch\,\mathrm{d}s \\ 
  &= -A(0)h'(0) + ch(0). 
\end{align*}
Taking $(h(0),h'(0))=(1,0)$, we infer $c=0$, so that we arrive at
\begin{equation}\label{eq:a-prime}
 A'(s)=B(s)-\int_0^s C(t)\,\mathrm{d}t, \qquad A'(0)=B(0).
\end{equation}
Changing variables with $\Phi_s : \partial\Omega \to \Sigma_s$ defined by $\Phi_s(y)=y-s\nu(y)$ we can write for appropriate functions $f$, 
\[
  \int_{\Sigma_s}f(x)\,\mathrm{d}S(x) = \int_{\partial\Omega} f(y-s\nu(y))J(y,s)\,\mathrm{d}S(y), 
\]
where $J$ satisfies $J(y,0)=1$ and $\partial_sJ(y,0)=-\di \nu(y)$. Indeed, given $\psi \in C^{\infty}(\partial\Omega)$ and its normal extension $\Psi$, by the divergence theorem and the co-area formula we can write 
\[
  \int_{\Sigma_s}\Psi\,\mathrm{d}S  - \int_{\partial \Omega} \psi\,\mathrm{d}S = -\int_{\{0<d(x)<s\}} \di(\Psi\nu) \,\mathrm{d}x = - \int_0^s\int_{\Sigma_r} \Psi \di(\nu) \,\mathrm{d}S\,\mathrm{d}r,
\]
where we have used that $\nu \cdot \nabla\Psi= 0$ and $|\nabla d(x)|=1$. Changing variables yields 
\[
  \int_{\partial\Omega} \psi(y)(J(y,s)-1) \,\mathrm{d}S(y) = -\int_0^s\int_{\partial\Omega} \psi(y) \di(\nu)(\Phi_r(y)) J(y,r) \,\mathrm{d}S(y)\,\mathrm{d}r.
\]
This implies $\partial_s J(y,s) = - \di(\nu)(\Phi_s(y)) J(y,s)$, which in particular gives $\partial_sJ(\cdot,0)=- \di(nu)$. 

Next, use that 
\[
 A(s)=\int_{\partial\Omega}J(y,s)P_s(y)\psi(y)\,\mathrm{d}S(y),
\]
equation \eqref{eq:a-prime} writes
\begin{equation}
  \label{eq.weak-def}
  \frac{\mathrm{d}}{\mathrm{d}s} \langle J(\cdot,s)P_s, \psi \rangle = B(s) - \int_0^s C(t)\,\mathrm{d}t.
\end{equation}
Viewing $B(s)$ and $C(s)$ as linear functionals of $\psi$, we see that $B$ (resp. $C$) is continuous in $H^{-1}(\partial\Omega)$ (resp. $H^{-2}(\partial\Omega)$), uniformly in $s$. 
Moreover, the continuity of $u$ and $p$ ensure that these functional depend continuously on $s$. Therefore the right-hand side of \eqref{eq.weak-def} defines a continuous $H^{-2}(\partial\Omega)$ valued function of $s$. Integrating \eqref{eq.weak-def} and using the densityof $C^{\infty}(\partial\Omega)$ in $H^2(\partial\Omega)$ we infer that 
\[
  s \mapsto J(\cdot, s) P_s \in C^1([0,s_0), H^{-2}(\partial\Omega)), 
\]
Multiplication by the smooth function $J^{-1}$ shows that finally 
\[
  s \mapsto  P_s \in C^1([0,s_0), H^{-2}(\partial\Omega)).
\]
Evaluating at $s=0$ we get 
\begin{align*}
 \left\langle\left.\partial_sP_s\right|_{s=0},\psi\right\rangle =A'(0)+\int_{\partial\Omega}p\di(\nu) \psi\,\mathrm{d}S=B(0)+\int_{\partial\Omega}p \di(\nu)\psi\,\mathrm{d}S = -\int_{\partial\Omega}(F : \nabla \nu)\psi\,\mathrm{d}S, 
\end{align*}
so that 
\[
  - \partial_s P_s \vert_{s=0} = (F : \nabla \nu)\vert_{\partial\Omega}, \qquad \text{in } H^{-2}(\partial\Omega).
\]

\medskip 
\noindent\textit{(iii) $\Longrightarrow$ (i).} 
Assume (\textit{iii}). Testing \eqref{eq:interior}
with $\Psi h \circ d$ for $h\in C_c^\infty((0,s_0))$ shows again that 
\[
  A'' - B' + C =0, \qquad \text{in } \mathcal{D}'((0,s_0)).
\]
Hence, \eqref{eq:derivative} holds for some constant $c$. The $C^1$ regularity of $P_s$ and the identity $\partial_s J(\cdot, 0) = - \di \nu $ give 
\[
  A'(0)= \langle \partial_s P_s \vert_{s=0}, \psi \rangle - \int_{\partial\Omega} p\di(\nu) \psi\,\mathrm{d}S = - \int_{\partial\Omega} (F:\nabla\nu + p\di(\nu)\psi \,\mathrm{d}S = B(0). 
\]
This implies again that $c=0$. Integration by parts in 
\[
  A'(s) - B(s) = - \int_0^s C(t)\,\mathrm{d}t 
\]
yields
\[
  \int_0^{s_0} (Ah''+Bh"+Ch)\,\mathrm{d}s = -A(0)h'(0), 
\]
which is (\textit{i}) for every test function of the form $\varphi = \Psi h \circ d$. To conclude, observe that any function $\varphi\in C^{\infty}(\overline\Omega)$ can be decomposed as 
\[
  \varphi = \Psi_0 h_0 \circ d + \Psi_1 h_1 \circ d + r, 
\]
where $h_0, h_1 \in C^\infty_c([0,s_0))$, the $\Psi_0, \Psi_1$ are constant along the normal directions and $r=\partial_\nu r=0$ on $\partial\Omega$. It sufficed indeed to choose $\psi_0=\varphi\vert_{\partial\Omega}$ and $\psi_1=-\partial_\nu\varphi \vert_{\partial\Omega}$, and $(h_0(0,h_0'(0)))=(1,0)$, $(h_1(0),h'_1(0))=(0,1)$. It remains to establish (\textit(i)) for $r$, which is simpler, because we have the bounds 
\[
  |r(x)| \lesssim d(x)^2, \qquad |\nabla r(x)| \lesssim d(x), \qquad |D^2r(x)| \lesssim 1 
\]
in a boundary collar. 
Consider a smooth cutoff $\chi_\varepsilon$ vanishing for $d(x) \leq \varepsilon$ and equal to one for $d(x)\geq 2\varepsilon$, with 
\[
  |\nabla \chi_\varepsilon(x)|\lesssim \varepsilon^{-1}, \qquad |D^2\chi_\varepsilon(x)| \lesssim \varepsilon^{-2}. 
\]
Testing the pressure equation in the interior against $\chi_\varepsilon r$, we get 
\[
  \int_\Omega (p\Delta(\chi_\varepsilon r) + F : D^2(\chi_\varepsilon r)) \,\mathrm{d}x = 0.
\]
Since we have $|D^2(\chi_\varepsilon r(x))| \lesssim 1$, and $\chi_\varepsilon r = r$ outside a boundary layer of width $2\varepsilon$, we obtain 
\[
  \int_\Omega (p\Delta r + F : D^2r) \,\mathrm{d}x = 0.
\]
Since $\partial_\nu r\vert_{\partial\Omega} = 0$ this established (\textit{i}) for $r$ and hence for every $\varphi \in C^{\infty}(\overline{\Omega})$.
One can then conclude by density of $C^{\infty}(\overline{\Omega})$ in $C^2(\overline{\Omega})$.

\medskip 
\noindent\textit{Improved regularity.} Now assume $u, p \in C^\alpha(\overline{\Omega})$ for some $\alpha \in (0,1)$. 
We see in particular from the expressions defining $B(s)$ and $C(s)$ that 
\[
  \|B(s) -B(s')\|_{H^{-2}(\partial\Omega)} + \|C(s)-C(s')\|_{H^{-2}(\partial\Omega)} \lesssim |s-s'|^{\alpha}, 
\]
and therefore we learn that $s \mapsto J(\cdot, s)P_s$ and therefore the function $s \mapsto P_s$ has regularity $C^1([0,s_0),H^{-2}(\partial\Omega))$. 

If we further assume $\alpha > 1/2$ then because  
\[
  |u(y-s\nu(y))\cdot \nu(y)| = |(u(y-s\nu(y))-u(y))\cdot \nu (y)| \lesssim s^\alpha,
\]
we can bound 
\[
  \left\| \frac{(u_s\cdot \nu)^2}{s} \right\|_{L^{\infty}(\partial\Omega)} \lesssim s^{2\alpha - 1} \to 0. 
\]
Since $P_0=p_0$, we have 
\[
  \frac{p_0-p_s}{s} = \frac{P_0-P_s}{s} + \frac{(u_s\cdot \nu)^2}{s}.
\]
It follows that
\[
  \frac{p_0-p_s}{s} \underset{s \to 0^+}{\longrightarrow}
  - \partial_s P_s\vert_{s=0} = (F : \nabla\nu) \vert_{\partial\Omega}, \qquad \text{in } H^{-2}(\partial\Omega). 
\]

\medskip
\noindent\textit{Uniqueness.} Assume $p_1, p_2 \in C^0(\overline{\Omega})$ satisfy any of the three formulations for a given velocity field $u$. Let $q=p_1-p_2$, which solves for every $\varphi \in C^2(\overline{\Omega})$ satisfying $\partial_\nu \varphi \vert_{\partial\Omega} = 0$, 
\[
  -\int_\Omega q \Delta \varphi = 0.
\]
Consider any smooth mean-zero function $f$ and let $\varphi$ be the mean-zero solution of 
\[
  \begin{array}{rcll}
  - \Delta \varphi & = & f & \text{ in } \Omega, \\ 
  \partial_\nu \varphi &=& 0 & \text{ on } \partial\Omega.   
  \end{array}
\]
If follows that $\varphi\in C^2(\overline{\Omega})$ and therefore 
\[
  \int_\Omega qf \,\mathrm{d}x=0, 
\]
which, by density implies that $q$ is constant, so that imposing zero-mean implies $p_1=p_2$. 
\end{proof}

\end{document}